\documentclass[11pt,a4paper]{article}
\usepackage[margin=1in]{geometry}
\usepackage{authblk}
\usepackage{xcolor}
\usepackage{tikz}
\usepackage{pgfplots}
\pgfplotsset{compat=1.18}
\definecolor{figA}{HTML}{287D8E}
\definecolor{figB}{HTML}{2155A3}
\definecolor{figC}{HTML}{BA5730}
\definecolor{figGray}{HTML}{57636E}
\pgfplotsset{triangleaxis/.style={
  width=\linewidth, height=0.78\linewidth,
  xmin=0.45, xmax=2.05, ymin=0,
  xtick={0.5,0.75,1,1.25,1.5,1.75,2},
  xlabel={$k/r$}, ylabel={$\Delta(S)/r$},
  tick label style={font=\footnotesize}, label style={font=\small},
  ymajorgrids, grid style={gray!20}, axis lines*=left,
  legend cell align=left,
  legend style={draw=none, fill=white, fill opacity=0.85, text opacity=1, font=\scriptsize},
  every axis plot/.append style={line width=0.8pt, mark size=1.3pt}}}
\usepackage[T1]{fontenc}
\usepackage[utf8]{inputenc}
\usepackage{amsmath,amsthm,amssymb,mathtools}
\usepackage{lmodern}
\usepackage{microtype}
\usepackage{graphicx,booktabs,array}
\usepackage[numbers,square,sort&compress]{natbib}
\usepackage{enumitem}
\usepackage{flafter}
\usepackage{hyperref}
\usepackage{bookmark}
\hypersetup{hidelinks,pdftitle={Rank Transitions in Randomly Projected Linear Programs},
 pdfauthor={Vu Khac Ky, Leo Liberti, Pierre-Louis Poirion, Marius Roland, Akiko Takeda},
 pdfsubject={Rank, active constraints, and feasibility restoration in randomly restricted linear programs}}
\setlist{itemsep=2pt,topsep=4pt,parsep=0pt}
\allowdisplaybreaks[1]
\numberwithin{equation}{section}
\newtheorem{theorem}{Theorem}[section]
\newtheorem{proposition}[theorem]{Proposition}
\newtheorem{lemma}[theorem]{Lemma}
\newtheorem{corollary}[theorem]{Corollary}
\theoremstyle{definition}
\newtheorem{remark}[theorem]{Remark}
\DeclareMathOperator{\range}{range}
\DeclareMathOperator{\rank}{rank}
\DeclareMathOperator{\dist}{dist}
\DeclareMathOperator{\diag}{diag}
\DeclareMathOperator{\supp}{supp}
\DeclareMathOperator{\sr}{sr}
\DeclareMathOperator{\gp}{gp}
\newcommand{\R}{\mathbb R}
\newcommand{\E}{\mathbb E}
\newcommand{\Prob}{\mathbb P}
\newcommand{\op}{\mathrm{op}}
\newcommand{\one}{\mathbf 1}
\newcommand{\LS}{L_S}
\title{Rank Transitions in Randomly Projected Linear Programs}

\author[1]{Vu Khac Ky\thanks{\texttt{kyvk2@fe.edu.vn}}}
\author[2]{Leo Liberti\thanks{\texttt{leo.liberti@polytechnique.edu}}}
\author[3]{Pierre-Louis Poirion\thanks{\texttt{pierre-louis.poirion@riken.jp}}}
\author[4]{Marius Roland\thanks{\texttt{mmmroland@gmail.com}}}
\author[5,3]{Akiko Takeda\thanks{\texttt{takeda@mist.i.u-tokyo.ac.jp}}}
\affil[1]{Department of Mathematics, FPT University, Vietnam}
\affil[2]{LIX, Ecole Polytechnique, France}
\affil[3]{RIKEN Center for Advanced Intelligence Project, Japan}
\affil[4]{Univ. Lille, Inria, CNRS, Centrale Lille, UMR 9189 CRIStAL, Lille, F-59000, France}
\affil[5]{Department of Mathematical Informatics, The University of Tokyo, Japan}
\date{}

\begin{document}
\maketitle
\begin{abstract}
We study feasibility and objective loss when the variables of a linear program are restricted to a Gaussian random subspace. Exact preservation of the optimal value holds almost surely once the subspace dimension reaches the rank of the constraint matrix. For nearly low-rank matrices, we derive two-sided probabilistic bounds on the objective loss under explicit geometric assumptions. These bounds characterize when reducing the dimension necessarily causes a significant objective loss, and when the original optimum can still be approximated accurately. We illustrate both regimes on a product-of-triangles family, where we prove a transition showing that approximate preservation of the optimal value can require substantially fewer dimensions than exact preservation.
\end{abstract}

\medskip

\section{Introduction}\label{sec:intro}
{Random projections are a standard tool for reducing the dimension of large problems in numerical linear algebra, machine learning and optimization \citep{halko2011finding,woodruff2014sketching,zhang2013dual,pilanci2015randomized,cartis2020rego}. In this paper, we restrict the variables of a Linear Program (LP) to a random subspace.}

Let $A\in\R^{m\times n}$, $b\in\R^m$, and $c\in\R^n$ be fixed{. We consider the LP in inequality form with $n$ variables, $m$ constraints and optimal value $v^\star$}:
\begin{equation}\label{eq:original}
  (P)\qquad v^\star=\max\{c^\top x:Ax\le b\}.
\end{equation}
The variables are unrestricted in sign. We assume that $P$ is feasible and has a finite optimum. {Fix a positive integer $k \in \{1,2,\ldots, n\}$, referred to as the projected dimension. Consider a random matrix ${S\in\R^{k\times n}}$ whose entries are sampled independently from the normal distribution $N(0,1/k)$. The matrix $S$ does not depend on the problem data. Let ${\LS=\range(S^\top)}$. The projected LP, with optimal value $v_S^\star$, is}
\begin{equation}\label{eq:restricted}
\begin{aligned}
 (P_S)\qquad v_S^\star
 &=\max\{c^\top x:Ax\le b,\ x\in\LS\}\\
 &=\max\{c^\top S^\top z:AS^\top z\le b\}.
\end{aligned}
\end{equation}
{Problem $P_S$ is the original LP with its variables restricted to the random subspace $\LS$. In the second expression of \eqref{eq:restricted}, the decision variables are ${z\in\R^k}$, so the projected LP has $k$ variables instead of $n$.} We measure {the} objective loss {of the projected LP} by
\begin{equation}\label{eq:loss}
  \Delta(S)=v^\star-v_S^\star,
\end{equation}
with {the convention} ${\Delta(S)=+\infty}$ if $P_S$ is infeasible. Whenever $P_S$ is feasible, its finite optimum is attained and ${\Delta(S)\ge0}$. {We say that the optimal value is preserved exactly, or that exact preservation holds, when ${\Delta(S)=0}$.}

{Restricting the variables can make the projected LP infeasible, or make its optimal value much smaller than $v^\star$. We study how much the projected dimension $k$ can be reduced while preserving the optimal value, exactly or approximately. For standard-form LPs, \citet{vu2018randomLP} replace the equality constraints by fewer random linear combinations of them. They show that, with high probability, this reduction preserves feasibility, and the optimal value up to a prescribed additive error. The number of combinations needed grows logarithmically with the number of variables, and also depends on the norms of the primal and dual optimal solutions. Numerical studies show that the quality of this reduction varies strongly between classes of LPs \citep{liberti2022practicalLP}. These results leave open when a loss is unavoidable, and which structure of an LP allows a large reduction.}

{We address both questions. We give conditions under which a positive objective loss is unavoidable, and we bound this loss from below. We also give conditions under which the optimal value is approximately preserved at a dimension much smaller than the one needed for exact preservation. Both sets of conditions depend on the rank of the constraint matrix, and on how well it is approximated by matrices of lower rank. Approximately low-rank matrices are frequent in data analysis \citep{Udell2019}. For LPs whose constraint matrix comes from such data, our results suggest why a large reduction may be possible.}

\subsection{Relation to the projection of equality constraints}\label{sec:bridge}
{The} dual of \eqref{eq:original} is the standard-form LP
\begin{equation}\label{eq:standard-dual}
  (D)\qquad \min\{b^\top\lambda:A^\top\lambda=c,\ \lambda\ge0\}.
\end{equation}
{The reduction of \citet{vu2018randomLP}, applied to $D$ with the Gaussian matrix $S$, replaces its equality constraints by ${SA^\top\lambda=Sc}$.
The reduced LP is}
\begin{equation}\label{eq:sketched-dual}
  (D_S)\qquad \min\{b^\top\lambda:SA^\top\lambda=Sc,\ \lambda\ge0\}.
\end{equation}
The dual of $D_S$ is {the projected LP} in \eqref{eq:restricted}.
{By LP duality, $\Delta(S)$ equals the decrease of the optimal value from $D$ to $D_S$.
Hence, our bounds on $\Delta(S)$ carry over, under the same assumptions, to the reduction of \citet{vu2018randomLP} with a Gaussian matrix.}

\subsection{Contributions and organization}\label{sec:contributions}

{We consider two settings for the constraint matrix $A$.
In the first, $A$ is arbitrary.
In the second, $A$ is nearly low-rank,
that is, its $r$ largest singular values are much larger than the remaining ones, for some integer $r<\rank(A)$. While $k$ denotes the projected dimension, $r$ represents the number of dominant singular directions of $A$. We investigate how the objective loss depends on the relationship between $k$ and $r$.
Item~\ref{it:exact} below concerns the first setting, and items~\ref{it:lower} to~\ref{it:window} concern the second.
Nevertheless, the lower bound of item~\ref{it:lower} also holds when $A$ is not nearly low-rank.}

\begin{enumerate}
\item\label{it:exact} \textbf{Exact preservation of the optimal value.}
We show that the optimal value is preserved exactly with probability one when ${k\ge\rank(A)}$.
Conversely, we give conditions under which exact preservation fails with probability one when ${k<\rank(A)}$.
For example, suppose that $P$ has a unique optimal solution, and that this solution is nonzero.
Then ${\rank(A)=n}$, and we show that exact preservation fails with probability one for every ${k<n}$.
Indeed, exact preservation then requires the random subspace $\LS$ to contain this solution, which happens with probability zero when ${k<n}$.

\item\label{it:lower} \textbf{Lower bounds from optimality conditions.}
Item~\ref{it:exact} shows when the objective loss $\Delta(S)$ is positive, but a positive loss can be negligible in practice.
We therefore bound $\Delta(S)$ from below.
For $k<r$, we show that, under conditions on the optimal solutions of $P$ and of its dual, $\Delta(S)$ is at least a positive constant times $\sqrt{(r-k)/r}$.
The constant depends on the LP but not on $S$, and the bound holds with a probability that tends to one as $r-k$ grows.
The bound follows from LP duality and complementary slackness.

\item\label{it:upper} \textbf{Upper bounds through feasible reconstruction.}
For $k\ge r$, we show that a feasible point of the projected LP can be reconstructed from an optimal solution of $P$ and a strictly feasible point $x^0$ of $P$, that is, a point with ${Ax^0<b}$.
This reconstruction succeeds with high probability when $k-r$ is sufficiently large,
provided that the singular values of $A$ beyond the $r$ largest are small enough compared with the entries of ${b-Ax^0}$.
The reconstructed point gives an upper bound on $\Delta(S)$ that is at most proportional to the $(r+1)$th largest singular value of $A$, divided by the smallest entry of ${b-Ax^0}$.

\item\label{it:window} \textbf{A two-sided transition in objective loss.}
Combining the lower and upper bounds, we identify conditions under which, with high probability, the objective loss is bounded away from zero for ${k\le(1-\theta)r}$ and small for ${k\ge(1+\theta)r}$, for any fixed ${\theta\in(0,1)}$.
We demonstrate this transition through a product-of-triangles family whose constraint matrix has rank $2r$ but only $r$ large singular values when a parameter $\varepsilon$ of the family is small.
We show that the relative loss ${\Delta(S)/v^\star}$ remains bounded away from zero with high probability when ${k\le(1-\theta)r}$, whereas it tends to zero in probability when ${k\ge(1+\theta)r}$ and $\varepsilon$ decreases sufficiently fast as $r$ grows.
Thus, on this family, our bounds locate the transition at $r$, up to any fixed fraction of $r$, whereas exact preservation needs ${k=2r}$.
Numerical experiments with ${r=60}$ illustrate both regimes.
\end{enumerate}

These results have two consequences.
First, item~\ref{it:lower} applies with ${r=n}$ when $P$ has a nonzero optimal solution and exactly $n$ constraints have positive optimal dual multipliers, with linearly independent rows.
Then, for any fixed ${\theta\in(0,1)}$, reducing the dimension from $n$ to $(1-\theta)n$ causes an objective loss bounded away from zero, with high probability.
Such a reduction therefore cannot approximate the optimal value arbitrarily well, however small $\theta$ is.
Second, when $A$ is nearly low-rank, items~\ref{it:upper} and~\ref{it:window} show that the dimension can be reduced from $n$ to $(1+\theta)r$ with an objective loss at most proportional to the $(r+1)$th largest singular value of $A$.
This guarantee requires a strictly feasible point $x^0$ for which the entries of ${b-Ax^0}$ are large compared with this singular value.
More broadly, these results suggest that the projected dimension needed for a small objective loss depends more on the singular values of the constraint matrix than on its number of variables.
These results suggest that singular-value information, together with the geometric and feasibility properties of the LP, can help guide the choice of the projected dimension.

\paragraph{Organization.}
In Section~\ref{sec:rank}, we show that the optimal value is preserved exactly when ${k\ge\rank(A)}$, and we introduce the product-of-triangles family.
In Section~\ref{sec:lower}, we prove the lower bounds on $\Delta(S)$ for ${k<r}$, and the failure of exact preservation for ${k<\rank(A)}$.
In Section~\ref{sec:upper}, we prove the upper bounds on $\Delta(S)$ for ${k\ge r}$, and similar bounds when the variables are restricted to the affine subspace ${a+\LS}$, where $a$ is a known feasible point (Section~\ref{sec:affine}).
In Section~\ref{sec:window}, we combine the lower bounds of Section~\ref{sec:lower} with the upper bounds of Section~\ref{sec:upper}, and we prove the transition on the product-of-triangles family.
In Section~\ref{sec:experiments}, we compare these bounds with the values of $\Delta(S)$ computed for instances of this family.
In Section~\ref{sec:discussion}, we discuss the limitations of our results and further research questions.
The appendices contain probability estimates for Gaussian matrices, the proofs omitted from Section~\ref{sec:upper}, additional upper and lower bounds on $\Delta(S)$, and the details of the numerical experiments.

\subsection{Related work}

\paragraph{Random projections of LPs and QPs.}
The reduction of \citet{vu2018randomLP}, described in the introduction and in Section~\ref{sec:bridge}, extends to symmetric conic programs \citep{liberti2021randomConic}.
Related geometric results concern membership and separation under Gaussian projections \citep{vu2019membership}.
The projected LP considered here is the linear case of the projected quadratic program studied by \citet{dambrosio2020randomQP}.
Like our upper bounds, that work restores feasibility by scaling a point toward an interior point.
Random column sampling provides a different reduction: it retains a subset of the original variables, with guarantees that depend on the sampling distribution \citep{akchen2025column}.
Our results complement the upper bound of \citet{vu2018randomLP} with lower bounds on the objective loss, and they relate the projected dimension to the rank and the singular values of the constraint matrix.

Aggregate linear inequalities are proposed in \cite{poirion2-laa} using nonnegative random matrices, thereby obtaining relaxations of the original LP with probabilistic guarantees on their optimal values. Random aggregations of linear equality and inequality constraints are proposed in \cite{deyxu26} using Lagrangian duality and generic chaining. In the inequality case, Gaussian aggregation is used together with a nonnegative transformation of the dual multipliers to approximately preserve the dual bound. Our analysis differs in that we derive lower bounds on the objective loss, identify conditions under which exact preservation fails, and relate approximate preservation to the singular values of the constraint matrix through feasible reconstruction. Specifically, our upper bounds do not require a bounded domain for the dual variables, but instead rely on the existence of a strictly feasible primal point and bounds on its reconstruction error.

\paragraph{Sketching and randomized matrix approximation.}
Randomized methods for low-rank matrix approximation multiply a matrix by a random matrix.
Their error bounds depend on the singular values beyond the target rank, and they decrease as the number of random vectors exceeds this rank \citep{halko2011finding,woodruff2014sketching,martinsson2020randomized}.
Our upper bounds have the same structure, with $r$ as the target rank and $k$ as the number of random vectors.
For constrained least squares, \citet{pilanci2015randomized} analyze random projections of the residual, with guarantees that depend on the geometry of feasible directions at an optimal solution.
The iterative Hessian sketch instead approximates the Hessian in a sequence of subproblems while keeping the original feasible set \citep{pilanci2016iterative}.
For regularized convex problems, related analyses use spectral properties and convex duality to bound the errors introduced by random projections \citep{lacotte2022adaptive,zhang2013dual}.
In particular, \citet{lacotte2022adaptive} restrict the variables to random subspaces, as we do.
\citet{zhang2013dual} use the assumption that the data matrix has low rank, or is close to a matrix of low rank, to guarantee the recovery of the optimal solution.
In these works, the reduced problem keeps the original constraints or has none, so every point it returns is feasible for the original problem.
In our setting, the random subspace may contain no feasible point of $P$, so the projected LP can be infeasible.
This is why our upper bounds need a strictly feasible point.

\paragraph{Low effective dimensionality.}
Random subspaces have also been used to optimize functions with low effective dimensionality, that is, functions that depend on only a few linear combinations of the variables \citep{wang2016rembo,cartis2020rego}.
Among the points of a random subspace at which these combinations take prescribed values, consider the one whose coefficient vector in the random basis has minimum Euclidean norm.
Its remaining coordinates follow a multivariate $t$ distribution.
This distribution has been used to analyze feasibility under bound constraints \citep{cartis2023bound}.
Other results use the geometry of intersections between random subspaces and convex cones \citep{cartis2023global}.
An LP whose constraint matrix is nearly low-rank has a similar structure, since its constraints depend mainly on $r$ linear combinations of the variables.
Our reconstruction in Section~\ref{sec:upper} is built in the same way, and we use its distribution to bound the violations of the constraints.

\paragraph{Error bounds and phase transitions.}
Error bounds relate the constraint violation of a point, its distance to the set of feasible or optimal solutions, and its objective value.
Relevant results include estimates based on a Slater point \citep{nedic2009approximate}, Hoffman's bound for linear inequalities \citep{hoffman1952approximate}, and weak sharp minima \citep{burke1993weak}.
These estimates involve constants that depend on the problem.
Our bounds are of this type, and they give the constants explicitly, in terms of the optimal dual multipliers, the corresponding constraint rows, and the entries of ${b-Ax^0}$ for a strictly feasible point $x^0$.
\citet{amelunxen2014living} use conic integral geometry to locate the transition between the success and the failure of exact recovery in convex programs with random data.
We study instead how large the objective loss is when exact preservation fails, and when it is still small.
Our transition at $r$ holds under conditions on the LP, and not for every LP whose constraint matrix has $r$ large singular values.

\subsection{Notation}\label{sec:notation}
All dimensions $m,n,k$ are positive integers, and $r$ denotes an integer with ${1\le r\le\rank(A)}$.
For a subspace $H$, $P_H$ denotes the orthogonal projector onto $H$, and ${\dist(a,H)=\|a-P_Ha\|_2}$ the Euclidean distance from a vector $a$ to $H$.
For a matrix $B$, we write $B^\dagger$ for its Moore--Penrose inverse, $\|B\|_\op$ for its spectral norm, $\|B\|_F$ for its Frobenius norm, $\|B\|_{2\to\infty}$ for the largest Euclidean norm of its rows, and $\|B\|_{1\to2}$ for the largest Euclidean norm of its columns.
A matrix $A_r$ of rank $r$ has a compact Singular Value Decomposition (SVD) $A_r=U_r\Sigma_rV_r^\top$, where $U_r$ and $V_r$ have orthonormal columns and $\Sigma_r$ is diagonal with positive entries.

The subspaces spanned by the columns of $V_r$, the optimal solutions, the optimal dual solutions, and the strictly feasible points of $P$ that we use are fixed independently of $S$.
We assume ${c\ne0}$ unless stated otherwise, since every feasible projected LP has zero objective loss when ${c=0}$.
Logarithms are natural.
A probability lower bound in our results may be negative for small dimensions, and the result then holds trivially.
A matrix with no rows or no columns has norm zero; such matrices appear in boundary cases, for example when ${r=n}$.

\section{Exact preservation and a structured family}\label{sec:rank}
In this section, we study exact preservation of the optimal value, and we introduce a family of LPs that we use to illustrate our results.
The question here is whether ${\Delta(S)=0}$, whereas the next sections bound $\Delta(S)$ when it is positive.
In Section~\ref{sec:exact}, we first show that the optimal value is preserved exactly, almost surely, once ${k\ge\rank(A)}$, and we characterize exact preservation through the set of optimal solutions.
In Section~\ref{sec:family-definition}, we then introduce the product-of-triangles family.

\subsection{Exact preservation}\label{sec:exact}
Fix an optimizer $x^\star$ and an optimal dual multiplier $\lambda^\star\ge0$ with $A^\top\lambda^\star=c$, independently of $S$. Their existence is guaranteed by LP duality. Consequently, both the constraint vector $Ax$ and the objective $c^\top x$ depend only on the row-space coordinates of $x$. These are the coordinates of the orthogonal projection of $x$ onto the row space of $A$, in an orthonormal basis of this space. This is the reason the rank of $A$, rather than the number of variables, suffices for exact preservation and no other assumption is required.

\begin{theorem}[Preservation at the true rank]\label{thm:exact}
If $\rank(A)=\rho$, then $\Delta(S)=0$ almost surely for every $k\ge\rho$.
\end{theorem}
\begin{proof}
Consider a singular value decomposition of $A$ as $A=U\Sigma V^\top$, where $V\in\R^{n\times\rho}$ has orthonormal columns. The matrix $SV$ is Gaussian: since ${V^\top V=I_\rho}$, its entries are independent $N(0,1/k)$ variables. It has full column rank almost surely when $k\ge\rho$, because the determinant of its first $\rho$ rows is a nonzero polynomial in these entries, which vanishes with probability zero. Thus there is $z\in\R^k$ such that
\[
  (SV)^\top z=V^\top x^\star.
\]
For $\widehat x=S^\top z$, this identity gives $A\widehat x=U\Sigma V^\top S^\top z = U\Sigma (SV)^\top z = Ax^\star\le b$. It also gives
\[
  c^\top\widehat x=(\lambda^\star)^\top A\widehat x
  =(\lambda^\star)^\top Ax^\star=c^\top x^\star.
\]
Hence $\widehat x$ is feasible for $P_S$ and has the original optimal value. This proves the gap $\Delta(S)=0$.
\end{proof}

Theorem~\ref{thm:exact} shows that choosing ${k=\rank(A)}$ preserves the optimal value almost surely, whatever the number of variables $n$.
The theorem need not reconstruct the particular optimizer $x^\star$; it reconstructs a point with the same row-space coordinates. This distinction matters when $A$ has a nontrivial nullspace.

\begin{proposition}[The optimal face]\label{prop:face}
Let $F^\star=\{x:Ax\le b,\ c^\top x=v^\star\}$ be the set of all optimizers of the original LP. Then $\Delta(S)=0$ if and only if $F^\star\cap\LS\ne\varnothing$. In particular, if $F^\star=\{x^\star\}$ and $x^\star\ne0$, then $\Delta(S)>0$ almost surely for every $k<n$.
\end{proposition}
\begin{proof}
We prove both directions of the equivalence, and then the particular case.

($\Leftarrow$) Suppose first that $\bar x\in F^\star\cap\LS$. Then the projected problem retains an optimizer of the original LP: $\bar x$ is feasible
for both problems and satisfies $c^\top\bar x=v^\star$. Moreover, every feasible point of the projected problem is feasible for the original LP, so its optimal value cannot exceed $v^\star$. Thus $v^\star=c^\top\bar x\le v_S^\star\le v^\star$, which gives $\Delta(S)=0$.

($\Rightarrow$) Conversely, if $\Delta(S)=0$, the projected LP is feasible with finite optimal value $v_S^\star=v^\star$. It therefore attains its optimum, as any LP with a finite optimal value does, at some $x_S\in\LS$ satisfying $Ax_S\le b$ and ${c^\top x_S=v_S^\star=v^\star}$. Hence $x_S\in F^\star\cap\LS$.

\emph{Particular case.} Finally, when $F^\star=\{x^\star\}$, that is, when $P$ has a unique optimal solution, exact preservation is equivalent to $x^\star\in\LS$. For $k<n$, rotational invariance of $S$ makes $\LS$ a Haar $k$-dimensional subspace of $\R^n$. Such a subspace contains a fixed nonzero vector with probability zero. Since ${x^\star\ne0}$, almost surely ${x^\star\notin\LS}$, so ${F^\star\cap\LS=\varnothing}$ and the equivalence gives ${\Delta(S)>0}$.
\end{proof}

\subsection{A guiding example: a product-of-triangles family}
\label{sec:family-definition}

To illustrate why exact and approximate preservation may require different projected dimensions, we consider a family whose constraint matrix has true rank $2r$ but only $r$ dominant singular directions. The example also makes the two geometric mechanisms behind the bounds explicit. The LP of this family is separable: it splits into $r$ independent LPs with two variables each, which one would solve directly in practice. We use it only to illustrate our results, because all the quantities in our bounds are explicit for it.

\begin{figure}[htbp]
\centering
\begin{tikzpicture}[
    x=1.3cm, y=1.05cm,
    >=stealth, font=\footnotesize
]
  \coordinate (A) at (-1,-1);
  \coordinate (B) at (-1,1);
  \coordinate (C) at (1,0);

  \fill[gray!12] (A) -- (B) -- (C) -- cycle;

  \draw[->,gray!55,thin]
    (-1.65,0) -- (1.85,0)
    node[below,black] {$u_i$};
  \draw[->,gray!55,thin]
    (0,-1.45) -- (0,1.45)
    node[above,black] {$v_i$};

  \draw[thick] (A) -- (B) -- (C) -- cycle;
  \fill (A) circle (1.3pt);
  \fill (B) circle (1.3pt);
  \fill (C) circle (1.3pt);

  \node[above left] at (B) {$(-1,2/\varepsilon)$};
  \node[below left] at (A) {$(-1,-2/\varepsilon)$};
  \node[above right] at (C) {$(1,0)$};

  \node[anchor=west] at (0.35,0.82)
    {$u_i+\varepsilon v_i=1$};
  \node[anchor=west] at (0.35,-0.82)
    {$u_i-\varepsilon v_i=1$};
\end{tikzpicture}
\caption{Feasible region for one coordinate pair $(u_i,v_i)$.}
\label{fig:triangle}
\end{figure}
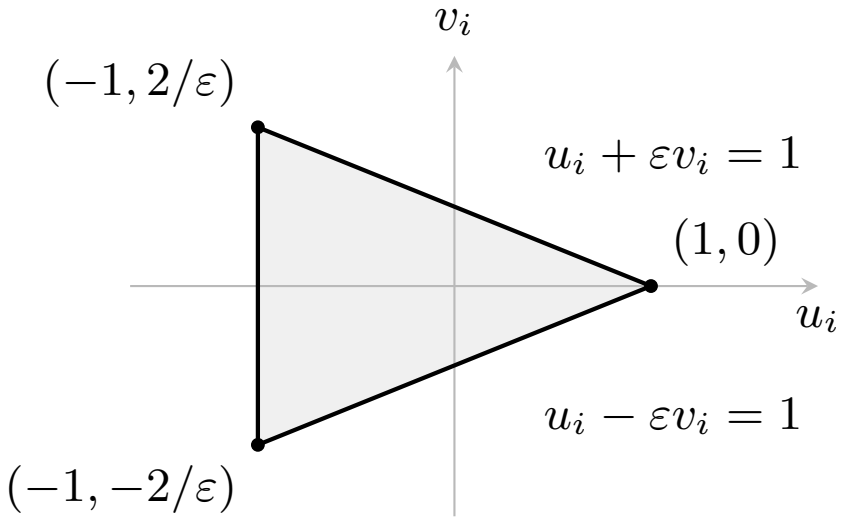

For $r\ge2$ and $0<\varepsilon\le1$, consider the LP
\begin{equation}\label{eq:triangles}
\begin{aligned}
\max_{u,v\in\R^r}\quad &\one^\top u\\
\text{subject to}\quad
&u_i+\varepsilon v_i\le1,\quad u_i-\varepsilon v_i\le1,\\
&-u_i\le1\qquad (1\le i\le r).
\end{aligned}
\end{equation}
For each $i$, the constraints are equivalent to
$-1\le u_i\le1$ and $|v_i|\le(1-u_i)/\varepsilon$.
They define a triangle in the $(u_i,v_i)$-plane with
vertices $(-1,-2/\varepsilon)$, $(-1,2/\varepsilon)$ and $(1,0)$;
see Figure~\ref{fig:triangle}.
Since the constraints do not couple different coordinate
pairs, the full feasible set is the Cartesian product
of $r$ such triangles.

Since $u_i\le1$ for every $i$, the objective is at most $r$, and this value is attained at $(u,v)=(\one,0)$. Equality requires $u=\one$, which forces $v=0$, since the first two constraints then give ${\varepsilon v_i\le0}$ and ${\varepsilon v_i\ge0}$ for every $i$. Thus $(\one,0)$ is the unique optimizer.

At $u=v=0$, every inequality is satisfied with slack one,
so the origin is strictly feasible (a Slater point).
Since the origin belongs to every subspace $\LS$, every projected
LP remains feasible. Thus, in this example, projection
may reduce the optimal value but cannot destroy feasibility.

Let $A_\varepsilon$ be its $3r\times2r$ constraint matrix.
Grouping the constraints by type gives
\begin{equation}\label{eq:triangle-spectrum}
A_\varepsilon=
\begin{pmatrix}
I_r & \varepsilon I_r\\
I_r & -\varepsilon I_r\\
-I_r & 0
\end{pmatrix},
\qquad
A_\varepsilon^\top A_\varepsilon
=
\begin{pmatrix}
3I_r & 0\\
0 & 2\varepsilon^2I_r
\end{pmatrix}.
\end{equation}
The off-diagonal blocks of $A_\varepsilon^\top A_\varepsilon$ cancel because the first two
constraint groups have opposite coefficients for $v$. Thus, $A_\varepsilon$ is nearly low-rank, with $r$ large singular values, when $\varepsilon$ is small.

The objective depends only on $u$. Averaging the constraints ${u_i+\varepsilon v_i\le1}$ and ${u_i-\varepsilon v_i\le1}$ for each $i$ and summing gives $\one^\top u\le r$.
Since this bound is attained, assigning multipliers
$1/2$, $1/2$, and $0$ to the three constraints for each $i$
gives an optimal dual solution. Indeed, these multipliers are nonnegative and satisfy ${A_\varepsilon^\top\lambda=(\one,0)}$. Their dual objective value $r$ equals the optimal value of \eqref{eq:triangles}, so they are optimal by weak duality.

This family distinguishes exact from approximate preservation.
For every $\varepsilon>0$, $A_\varepsilon$ has rank $2r$,
and the optimizer is unique and nonzero.
Proposition~\ref{prop:face} therefore rules out exact
preservation almost surely for $k<2r$.
At $k=2r$, exact preservation holds because
$\LS=\R^{2r}$ almost surely. This is confirmed by Theorem~\ref{thm:exact}, since ${\rank(A_\varepsilon)=2r}$.

In contrast, Section~\ref{sec:family-proof} establishes
a transition near $r$ for approximate preservation.
For any fixed $0<\theta<1$, when $k\le(1-\theta)r$,
the relative loss $\Delta(S)/r$ remains bounded away from zero with
high probability, even as $\varepsilon$ decreases.
In contrast, when $(1+\theta)r\le k\le2r$, where $2r$ is the number of variables, the relative
loss can be made small with high probability by taking
$\varepsilon$ sufficiently small.

The two regimes can be explained as follows. Optimality requires $u=\one$, and an objective value close to $r$ requires $u$ close to $\one$, for every $\varepsilon$. When $k<r$, this is almost
surely impossible within the projected subspace.
Indeed, write ${S=[S_u,S_v]}$ with ${S_u,S_v\in\R^{k\times r}}$. The points of $\LS$ are ${S^\top z=(S_u^\top z,S_v^\top z)}$, so their vectors $u$ form the subspace $\range(S_u^\top)$ of $\R^r$, of dimension at most $k$. As in the proof of Proposition~\ref{prop:face}, this subspace almost surely does not contain $\one$ when ${k<r}$.
For $k\ge r$, we can match $u=\one$ almost surely,
but the resulting point may violate the constraints ${u_i\pm\varepsilon v_i\le1}$.
Small violations can be corrected by scaling the point
slightly toward the origin, with little objective loss.

\section{Lower bounds from active constraints}\label{sec:lower}
In this section, we bound the objective loss $\Delta(S)$ from below.
Whereas Section~\ref{sec:rank} shows when exact preservation fails, these bounds show how large the objective loss is when ${k<r}$.
In Section~\ref{sec:coordinate-bound}, we first show that, at a feasible point, the difference between $v^\star$ and the objective value bounds the distance to an optimizer along $r$ selected directions.
In Section~\ref{sec:direct-lower}, we then show that the points of a random subspace of dimension ${k<r}$ stay away from the optimizer along these directions, which gives the lower bound of Theorem~\ref{thm:lower}.
Finally, in Section~\ref{sec:exact-separation}, we show when exact preservation fails below the rank of $A$ and give a lower bound for constraint matrices of full column rank.

\subsection{A coordinate error bound}\label{sec:coordinate-bound}
We fix an optimal primal--dual pair $(x^\star,\lambda^\star)$ and write
\[
 s^\star=b-Ax^\star,\qquad J=\supp(\lambda^\star),\qquad
 \mu=\min_{i\in J}\lambda_i^\star>0.
\]
The indices in $J$ correspond to positive optimal dual multipliers;
some active constraints may have zero multipliers.
Complementary slackness gives $s_J^\star=0$ and hence
$(\lambda^\star)^\top(b-Ax^\star)=0$.
Together with dual feasibility $A^\top\lambda^\star=c$,
this yields, for every feasible point $x$ of $P$,
\begin{equation}\label{eq:slack-loss}
c^\top(x^\star-x)
=(\lambda^\star)^\top(b-Ax)
=\sum_{i\in J}\lambda_i^\star\bigl(b_i-(Ax)_i\bigr)
\ge\mu\|b_J-A_Jx\|_1.
\end{equation}

Thus, a small objective loss requires the constraints with positive optimal dual multipliers to be nearly tight.
We will show that a low-dimensional Gaussian subspace may
prevent these constraints from being simultaneously nearly tight,
forcing a loss in objective value.
Note that although the bound based on the smallest positive multiplier $\mu$ need not be tight, it keeps the geometric argument short and
intuitive. A sharper bound is given in Remark~\ref{rem:sharper-constant} at the end of this section.

To obtain a lower bound on $\Delta(S)$, we first relate
objective loss to deviations from $x^\star$ along selected
directions. We will then estimate the smallest deviation
that any point in the projected subspace $\LS$ must have, and deduce a lower bound on $\Delta(S)$.

For an integer $r$ satisfying $1\le r\le\operatorname{rank}(A)$, let $V_r$ contain
the first $r$ columns of $V$ in the SVD of $A=U\Sigma V^\top$,
corresponding to the $r$ largest singular values.
For a nearly low-rank matrix $A$, as defined in Section~\ref{sec:contributions}, $r$ is the number of singular values that are much larger than the remaining ones.
The vector $V_r^\top x$ records the coordinates of $x$
along these directions, whose span we call the reference
subspace. For the lower bound, we additionally require
\begin{equation}\label{eq:active-span}
\range(V_r)\subseteq\range(A_J^\top).
\end{equation}
Thus, each column of $V_r$ is a linear combination
of the constraint rows with positive optimal dual multipliers,
so $A_Jx$ determines $V_r^\top x$.
Assumption~\eqref{eq:active-span} holds, for example, when $n$ constraints with linearly independent rows have positive optimal dual multipliers, since then ${\range(A_J^\top)=\R^n}$.
The matrix $A_J^\dagger A_J$ is the orthogonal projector onto $\range(A_J^\top)$, so assumption~\eqref{eq:active-span} gives ${V_r^\top=V_r^\top A_J^\dagger A_J}$.
Since $A_Jx^\star=b_J$, we thus have
\[
V_r^\top(x^\star-x)
=V_r^\top A_J^\dagger A_J(x^\star-x)\mathrel{=}V_r^\top A_J^\dagger(b_J-A_Jx).
\]
Taking norms gives
$\|V_r^\top(x^\star-x)\|_2
\le C_r\|b_J-A_Jx\|_1$, where
\begin{equation}\label{eq:Cr}
C_r:=\|V_r^\top A_J^\dagger\|_{1\to2}
    =\|(A_J^\top)^\dagger V_r\|_{2\to\infty}>0.
\end{equation}
Here we used ${\|My\|_2\le\|M\|_{1\to2}\|y\|_1}$, where $\|M\|_{1\to2}$ is the largest Euclidean norm of a column of $M$, as defined in Section~\ref{sec:notation}. The second expression of $C_r$ follows from ${\|M\|_{1\to2}=\|M^\top\|_{2\to\infty}}$ and ${(A_J^\dagger)^\top=(A_J^\top)^\dagger}$.
A coordinate error of size $d$ therefore requires total
slack at least $d/C_r$ on $J$.
Combining this with \eqref{eq:slack-loss}, every feasible
point $x$ of $P$ satisfies
\begin{equation}\label{eq:coordinate-loss}
c^\top(x^\star-x)\ge
(\mu/C_r)\|V_r^\top(x^\star-x)\|_2.
\end{equation}

The argument applies more generally to any $V_r$ with
orthonormal columns satisfying \eqref{eq:active-span},
not only to singular vectors.
It remains to determine how closely the coordinates
$V_r^\top x^\star$ can be matched by points in $\LS$.
By Inequality~\eqref{eq:coordinate-loss}, a lower bound on the coordinate error ${\|V_r^\top(x^\star-x)\|_2}$ over the feasible points $x$ of $\LS$ gives a lower bound on $\Delta(S)$.

\subsection{Lower bound from coordinate mismatch}\label{sec:direct-lower}

We now determine how closely points in $\LS$ can match
the coordinates $V_r^\top x^\star$.
Every point in $\LS$ has the form $x=S^\top z$, so
\[
V_r^\top x=(SV_r)^\top z
\in\range((SV_r)^\top).
\]
Thus, no choice of $z$ can make the coordinate error smaller
than the distance from $V_r^\top x^\star$ to this space.
That is, ${\|V_r^\top x^\star-(SV_r)^\top z\|_2\ge\dist(V_r^\top x^\star,\range((SV_r)^\top))}$ for every ${z\in\R^k}$.
This remains true when we additionally require $Ax\le b$.
The estimate from the previous subsection converts this
unavoidable error into a lower bound on objective loss.

\begin{theorem}[Lower bound from coordinate mismatch]
\label{thm:lower}
Assume \eqref{eq:active-span} and define $C_r$ by
\eqref{eq:Cr}. For every realization of $S$,
\begin{equation}\label{eq:lower-deterministic}
\Delta(S)\ge\frac{\mu}{C_r}
\dist\!\left(V_r^\top x^\star,\range((SV_r)^\top)\right)
=\frac{\mu}{C_r}
\|P_{\ker(SV_r)}V_r^\top x^\star\|_2.
\end{equation}
If $k<r$, then, with probability at least $1-2e^{-(r-k)/16}$,
\begin{equation}\label{eq:lower-probability}
\Delta(S)\ge\frac{\mu}{2C_r}
\sqrt{\frac{r-k}{r}}\,\|V_r^\top x^\star\|_2.
\end{equation}
\end{theorem}

\begin{proof}
We first prove the deterministic bound \eqref{eq:lower-deterministic}, and then the probabilistic bound \eqref{eq:lower-probability}.

\emph{Deterministic bound.} For every feasible point $x$ of $P$, \eqref{eq:slack-loss} and the
definition of $C_r$ give
\begin{equation}\label{eq:coordinate-sharpness}
c^\top(x^\star-x)
\ge\mu\|b_J-A_Jx\|_1
\ge\frac{\mu}{C_r}\|V_r^\top x^\star-V_r^\top x\|_2.
\end{equation}
If additionally $x \in\LS$, then ${x=S^\top z}$ for some ${z\in\R^k}$, so $V_r^\top x\in\range((SV_r)^\top)$, and the coordinate error $\|V_r^\top x^\star-V_r^\top x\|_2$ is at least the distance in
\eqref{eq:lower-deterministic}.

For a feasible projected LP, applying this bound at an
optimizer $x_S$ proves the inequality, since
$c^\top(x^\star-x_S)=\Delta(S)$.
The equality follows from
$\range((SV_r)^\top)^\perp=\ker(SV_r)$.
If the projected LP is infeasible, $\Delta(S)=+\infty$
and the bound remains valid.

\emph{Probabilistic bound.} Now suppose $k<r$. Since $V_r$ has orthonormal columns,
$SV_r$ has independent Gaussian entries and rank $k$
almost surely. By rotational invariance, its kernel
is a Haar-distributed $(r-k)$-dimensional subspace of
$\R^r$, meaning that it is uniformly distributed among
all subspaces of that dimension.

The vector $a:=V_r^\top x^\star$ is fixed independently
of $S$. The Haar projection bound in Lemma~\ref{lem:haar}
therefore gives
\[
\|P_{\ker(SV_r)}a\|_2
\ge\frac{1}{2}\sqrt{\frac{r-k}{r}}\,\|a\|_2
\]
with probability at least $1-2e^{-(r-k)/16}$.
Combining this with \eqref{eq:lower-deterministic}
proves \eqref{eq:lower-probability}.
\end{proof}

Theorem~\ref{thm:lower} shows that, when ${V_r^\top x^\star\ne0}$, a projected dimension ${k<r}$ leads to an objective loss at least proportional to $\sqrt{(r-k)/r}$, with a probability that tends to one as $r-k$ grows.
For $k<r$, the lower bound suggests that keeping the objective loss small requires $k$ to be close to $r$. For $k\geq r$, this lower bound no longer applies.
The probabilistic bound combines the LP-dependent estimate
\eqref{eq:coordinate-sharpness} with the Haar projection bound of Lemma~\ref{lem:haar}. Under assumption~\eqref{eq:active-span}, the selected directions lie in the span of the constraint rows with positive optimal dual multipliers. This span may be a proper subspace of the row space of $A$.
Thus, Theorem~\ref{thm:lower} only requires the selected $r$ singular directions to lie in the span of the constraint rows with positive optimal dual multipliers, rather than requiring these rows to span the entire row space of $A$.

\subsection{Exact preservation below the rank}\label{sec:exact-separation}

The lower bound of Theorem~\ref{thm:lower} complements Theorem~\ref{thm:exact}
by identifying conditions under which the true rank
is also necessary for exact preservation.

\begin{corollary}[Threshold for exact preservation]
\label{cor:exact-separation}
Suppose $\rank(A)=\rank(A_J)=r$, and let $V_r$ be an
orthonormal basis of the row space of $A$.
If $V_r^\top x^\star\ne0$, then $\Delta(S)>0$ almost surely
for $k<r$, whereas $\Delta(S)=0$ almost surely for $k\ge r$.
\end{corollary}

\begin{proof}
Since $\rank(A_J)=\rank(A)$, their row spaces coincide,
so \eqref{eq:active-span} holds.
For $k<r$, the fixed nonzero vector $V_r^\top x^\star$
has a nonzero projection onto the positive-dimensional
Haar subspace $\ker(SV_r)$ almost surely. Indeed, its orthogonal complement $\range((SV_r)^\top)$ is uniformly distributed among the $k$-dimensional subspaces of $\R^r$, and, as in the proof of Proposition~\ref{prop:face}, it almost surely does not contain the given nonzero vector $V_r^\top x^\star$.
Thus, the deterministic bound \eqref{eq:lower-deterministic}
in Theorem~\ref{thm:lower} gives $\Delta(S)>0$ almost surely.
For $k\ge r$, Theorem~\ref{thm:exact} gives
$\Delta(S)=0$ almost surely.
\end{proof}

The rank condition in Corollary~\ref{cor:exact-separation} also characterizes
the optimal face $F^\star$, that is, the set of optimal solutions defined in Proposition~\ref{prop:face}:
\[
F^\star=x^\star+\ker(A).
\]
Indeed, for a feasible point $x$, equality of objective
values forces all slacks on $J$, that is, the entries of ${b_J-A_Jx}$, to vanish, by \eqref{eq:slack-loss}.
Hence $A_J(x-x^\star)=0$, and the rank condition gives
$A(x-x^\star)=0$, since every row of $A$ is then a linear combination of the rows of $A_J$.
Conversely, adding a vector in $\ker(A)$ to $x^\star$
preserves both feasibility and the objective, since
$c=A^\top\lambda^\star$.
This explains the
assumption $V_r^\top x^\star\ne0$ in
Corollary~\ref{cor:exact-separation}: if
$V_r^\top x^\star=0$, then the origin is optimal
and belongs to every $\LS$, so $\Delta(S)=0$ for every $S$.

For a constraint matrix of full column rank, the probabilistic
bound further quantifies the loss when $k$ is a fixed
fraction below $n$.

\begin{corollary}[Quantitative loss below full rank]
\label{cor:fullrank-loss}
Suppose $\rank(A)=n$, $x^\star\ne0$, $|J|=n$, and
$A_J$ is nonsingular.
For any $0<\theta<1$ and $k\le(1-\theta)n$, with probability
at least $1-2e^{-\theta n/16}$,
\begin{equation}\label{eq:fullrank-lower}
\Delta(S)\ge
\frac{\mu}{2C_n}\sqrt{\theta}\,\|x^\star\|_2.
\end{equation}
\end{corollary}

\begin{proof}
Take $r=n$. Since $A_J$ is nonsingular,
\eqref{eq:active-span} holds.
Moreover, $V_n$ is orthogonal, so
$\|V_n^\top x^\star\|_2=\|x^\star\|_2$.
Substituting this identity and $n-k\ge\theta n$
into \eqref{eq:lower-probability} gives the stated
bound and probability.
\end{proof}

The quantitative bound identifies a positive loss level
determined by the LP data and the dimension reduction,
independently of $S$.
For any fixed $0<\theta<1$, reducing the dimension to
$k\le(1-\theta)n$ incurs a loss of at least
$(\mu/(2C_n))\sqrt{\theta}\,\|x^\star\|_2$
with probability at least $1-2e^{-\theta n/16}$.
Thus, even a small fixed fractional reduction below full
rank leaves an objective loss bounded away from zero, with a probability that tends to one as $n$ grows.
The guaranteed loss may be small, but it is present even
at an exact optimizer of the projected LP and cannot be
removed by solving that problem more accurately.

\begin{remark}[A weighted lower-bound constant]
\label{rem:sharper-constant}
Retaining the individual optimal dual multipliers gives a
potentially stronger bound. Let
$D_\lambda=\operatorname{diag}(\lambda_J^\star)$ and define
\[
\alpha_r
:=\|V_r^\top A_J^\dagger D_\lambda^{-1}\|_{1\to2}^{-1}
\ge\frac{\mu}{C_r}.
\]
For every feasible $x$, the weighted slacks are nonnegative,
and \eqref{eq:slack-loss} gives
$c^\top(x^\star-x)=\|D_\lambda(b_J-A_Jx)\|_1$.
Using the identity
$V_r^\top(x^\star-x)=
 V_r^\top A_J^\dagger(b_J-A_Jx)$
established in Section~\ref{sec:coordinate-bound}, we obtain
\[
\|V_r^\top(x^\star-x)\|_2
\le\alpha_r^{-1}\|D_\lambda(b_J-A_Jx)\|_1
=\alpha_r^{-1}c^\top(x^\star-x).
\]
The bound \eqref{eq:slack-loss} weights every constraint of $J$ by the smallest multiplier $\mu$, whereas $\alpha_r$ keeps the individual weights $\lambda_i^\star$.
Thus, $\mu/C_r$ can be replaced by $\alpha_r$ in the
lower bounds of Theorem~\ref{thm:lower} and Corollary~\ref{cor:fullrank-loss}, with the same probability guarantees.
\end{remark}

Appendix~\ref{app:dual} shows how to construct a dual certificate
that gives a lower bound on the objective loss for a given projection.

\section{Feasible reconstruction and upper bounds}
\label{sec:upper}

In this section, we bound $\Delta(S)$ from above for ${k\ge r}$.
These upper bounds complement the lower bounds of Section~\ref{sec:lower}, which hold for ${k<r}$, and show when the objective loss is small.
To do so, we seek a feasible point
in $\LS$ whose objective value is close to $v^\star$.
In Section~\ref{sec:reconstruction}, we first derive a deterministic bound in terms of
reconstruction errors.
In Section~\ref{sec:gaussian-errors}, we then estimate these errors
for Gaussian projections, which gives explicit upper bounds.
Finally, in Section~\ref{sec:affine}, we treat the case where the variables are restricted to the affine subspace ${a+\LS}$, where $a$ is a known feasible point.

Let $A_r$ be obtained by retaining the $r$ largest
singular values in the SVD of $A$, and write
\begin{equation}\label{eq:rank-reference}
A=A_r+E,\qquad A_r=U_r\Sigma_rV_r^\top.
\end{equation}
By the Eckart--Young--Mirsky theorem~\citep{Eckart1936,Mirsky1960}, $A_r$ is a best
rank-$r$ approximation of $A$ in both the spectral
and Frobenius norms. This property is useful because the residual $E$ appears in the upper bounds of this section.
The residual $E$ satisfies
$EV_r=0$ by orthogonality of the singular vectors.
Lemma~\ref{lem:fixed-vector} and Corollary~\ref{cor:rowwise} assume ${EV_r=0}$.

\subsection{Coordinate matching and feasibility restoration}\label{sec:reconstruction}

We first construct a point $x'\in\LS$ with the same
coordinates as $x$ along the reference subspace, namely
$V_r^\top x'=V_r^\top x$. Since
$A_r=U_r\Sigma_rV_r^\top$, this ensures $A_rx'=A_rx$,
so any change in the constraint vector $Ax$ is entirely
due to the residual $E$.

Suppose $k\ge r$. Then $SV_r$ has full column rank
almost surely. Indeed, since ${V_r^\top V_r=I_r}$, the entries of $SV_r$ are independent $N(0,1/k)$ variables.
As in the proof of Theorem~\ref{thm:exact}, such a matrix with ${k\ge r}$ has full column rank almost surely.
Writing $x'=S^\top\zeta\in\LS$, where $\zeta\in\R^k$ collects the coefficients of $x'$ on the rows of $S$, the
coordinate-matching condition becomes
\(
(SV_r)^\top\zeta=V_r^\top x.
\)
This linear system has $r$ equations and $k$ unknowns, and it is solvable because $(SV_r)^\top$ has full row rank.
Among its solutions, we choose the one of minimum Euclidean norm, which is ${\zeta=((SV_r)^\top)^\dagger V_r^\top x}$.
We call the point $S^\top\zeta$ the reconstruction of $x$ and write
\begin{equation}\label{eq:reconstruction}
T_Sx=S^\top\bigl((SV_r)^\top\bigr)^\dagger V_r^\top x.
\end{equation}
By construction,
\begin{equation}\label{eq:matching}
T_Sx\in\LS,\qquad
V_r^\top T_Sx=V_r^\top x,\qquad
A(T_Sx-x)=E(T_Sx-x).
\end{equation}
The last identity follows from $A_r(T_Sx-x)=0$.

If $E=0$, applying this construction to $x^\star$
preserves feasibility and the optimal value. Indeed, Relations~\eqref{eq:matching} then give ${AT_Sx^\star=Ax^\star}$.
Hence ${c^\top T_Sx^\star=(\lambda^\star)^\top AT_Sx^\star=(\lambda^\star)^\top Ax^\star=v^\star}$.
For $E\ne0$, the point $T_Sx^\star$ may violate some
constraints. We correct these violations by moving
toward a strictly feasible point within $\LS$.

For this purpose, fix a Slater point $x^0$ of $P$, that is, a point with ${Ax^0<b}$, independently
of $S$, and write
\begin{equation}\label{eq:slater-data}
s^0=b-Ax^0>0,\qquad
D_0=\diag(s_1^0,\ldots,s_m^0),\qquad
G_0=v^\star-c^\top x^0
=(\lambda^\star)^\top s^0>0.
\end{equation}
Here $s_i^0$ is the slack in constraint $i$, and
$D_0$ is the diagonal matrix of these slacks.
The quantity $G_0$ is the objective loss at $x^0$, and the equality ${v^\star-c^\top x^0=(\lambda^\star)^\top s^0}$ follows from Relation~\eqref{eq:slack-loss} with ${x=x^0}$.
Moreover, ${G_0>0}$ because ${s^0>0}$, ${\lambda^\star\ge0}$, and ${\lambda^\star\ne0}$ since ${A^\top\lambda^\star=c\ne0}$.
We measure reconstruction errors relative to these slacks.

When $x^0=0$, we have ${s^0=b}$, and the correction divides $T_Sx^\star$ by ${1+\beta_\star}$.
Indeed, a violation of constraint $i$ by at most $\beta_\star s_i^0$ means ${(AT_Sx^\star)_i\le(1+\beta_\star)b_i}$.
If this holds for every $i$, the point $T_Sx^\star/(1+\beta_\star)$
belongs to $\LS$ and is feasible for $P_S$.
For a general $x^0$, we use its reconstruction $T_Sx^0$,
since $x^0$ itself need not belong to $\LS$.
Provided $T_Sx^0$ remains strictly feasible, interpolation
between $T_Sx^\star$ and $T_Sx^0$ restores feasibility.
The interpolated point belongs to $\LS$, since both $T_Sx^\star$ and $T_Sx^0$ do.
The next theorem specifies the interpolation weight
and bounds the resulting objective loss.

\begin{theorem}[Feasibility restoration by Slater interpolation]
\label{thm:interpolation}
Suppose $SV_r$ has full column rank and let
$\beta_0,\beta_\star\ge0$ satisfy
\begin{equation}\label{eq:beta-bounds}
\begin{aligned}
\|D_0^{-1}A(T_Sx^0-x^0)\|_\infty&\le\beta_0,\\
\|D_0^{-1}A(T_Sx^\star-x^\star)\|_\infty&\le\beta_\star.
\end{aligned}
\end{equation}
If $\beta_0<1$, then the problem $P_S$ is feasible and
\begin{equation}\label{eq:interpolation-bound}
\frac{\Delta(S)}{G_0}
\le\frac{2\beta_\star}{1-\beta_0+\beta_\star}.
\end{equation}
If also $c\in\range(V_r)$, the numerator can be replaced
by $\beta_\star$.
In both cases, a feasible point is
\begin{equation}\label{eq:interpolation-point}
\widehat x=(1-\omega)T_Sx^\star+\omega T_Sx^0,
\qquad
\omega=\frac{\beta_\star}{1-\beta_0+\beta_\star}.
\end{equation}
\end{theorem}

Theorem~\ref{thm:interpolation} involves no probability.
Its bound on $\Delta(S)/G_0$ is at most ${2\beta_\star/(1-\beta_0)}$, which is small when $\beta_\star$ is small compared with ${1-\beta_0}$.

\begin{proof}
We first show that $\widehat x$ is feasible for $P_S$.
We then show that Inequality~\eqref{eq:interpolation-bound} holds, and finally that its numerator can be replaced by $\beta_\star$ when ${c\in\range(V_r)}$.

\emph{Feasibility of $\widehat x$.}
Put $e^0=A(T_Sx^0-x^0)$ and
$e^\star=A(T_Sx^\star-x^\star)$.

Since $D_0=\diag(s_1^0,\ldots,s_m^0)$, Inequalities~\eqref{eq:beta-bounds} imply
$|e^0|\le\beta_0s^0$ and
$|e^\star|\le\beta_\star s^0$ componentwise.
Using $b-Ax^0=s^0$ and $b-Ax^\star\ge0$, we obtain
\[
b-AT_Sx^0= (b-Ax^0) -(AT_Sx^0 -Ax^0) = s^0-e^0\ge(1-\beta_0)s^0,
\]
and
\[
b-AT_Sx^\star
= (b-Ax^\star) -(AT_Sx^\star -Ax^\star) = (b-Ax^\star)-e^\star\ge-\beta_\star s^0.
\]

Since $\beta_0<1$, the point $T_Sx^0$ remains strictly
feasible. Because ${\beta_\star\ge0}$ and ${1-\beta_0>0}$, Definition~\eqref{eq:interpolation-point} gives ${0\le\omega\le1}$ and ${\omega(1-\beta_0)=(1-\omega)\beta_\star}$.
The choice of $\omega$ balances the slack of $T_Sx^0$
against the possible violations at $T_Sx^\star$:
\[
b-A\widehat x = (1 - \omega)\bigl[ b - AT_Sx^\star\bigr] + \omega \bigl[ b - AT_Sx^0\bigr]
\ge\bigl[\omega(1-\beta_0)
-(1-\omega)\beta_\star\bigr]s^0=0.
\]
Both reconstructed points
belong to $\LS$, and so does $\widehat x$. Hence $\widehat x$ is feasible for $P_S$.

\emph{Objective loss at $\widehat x$.}
Recall that $c=A^\top\lambda^\star$ with $\lambda^\star\ge0$, and $G_0=(\lambda^\star)^\top s^0$.
Since $|e^\star|\le\beta_\star s^0$ and
$|e^0|\le\beta_0 s^0$ componentwise, taking the inner product with ${\lambda^\star\ge0}$ gives
\[
-\langle\lambda^\star,e^\star\rangle
\le\beta_\star G_0,\qquad
-\langle\lambda^\star,e^0\rangle
\le\beta_0 G_0.
\]
Since $v^\star=c^\top x^\star$,
$G_0=v^\star-c^\top x^0$, and ${c^\top y=\langle\lambda^\star,Ay\rangle}$ for every ${y\in\R^n}$, we obtain
\begin{align*}
v^\star-c^\top T_Sx^\star
&=-c^\top(T_Sx^\star-x^\star) = {-}\langle\lambda^\star,e^\star\rangle
\le\beta_\star G_0,\\
v^\star-c^\top T_Sx^0
&=G_0-c^\top(T_Sx^0-x^0) =G_0-\langle\lambda^\star,e^0\rangle
\le(1+\beta_0)G_0.
\end{align*}
Taking the same convex combination yields
\[
v^\star-c^\top\widehat x = (1 - \omega)\bigl[ v^\star - c^\top T_Sx^\star\bigr] + \omega \bigl[ v^\star - {c^\top}T_Sx^0\bigr]
\le\bigl[(1-\omega)\beta_\star
+\omega(1+\beta_0)\bigr]G_0
=\frac{2\beta_\star G_0}{1-\beta_0+\beta_\star}.
\]
The last equality follows from Definition~\eqref{eq:interpolation-point}, which gives ${1-\omega=(1-\beta_0)/(1-\beta_0+\beta_\star)}$.
Since $\widehat x$ is feasible for $P_S$, we obtain
\[
\Delta(S)=v^\star-v_S^\star
\le v^\star-c^\top\widehat x
\le \frac{2\beta_\star G_0}{1-\beta_0+\beta_\star},
\]
which shows that Inequality~\eqref{eq:interpolation-bound} holds.

\emph{Aligned objective.}
If $c\in\range(V_r)$, write ${c=V_rw}$ with ${w\in\R^r}$.
The coordinate matching ${V_r^\top T_Sx=V_r^\top x}$ in Relations~\eqref{eq:matching} then gives ${c^\top T_Sx=w^\top V_r^\top T_Sx=w^\top V_r^\top x=c^\top x}$ for every $x$.
Thus, the reconstructed points retain their original
objective values, and
$v^\star-c^\top\widehat x=\omega G_0{=\beta_\star G_0/(1-\beta_0+\beta_\star)}$.
This removes the factor $2$ from the numerator of Inequality~\eqref{eq:interpolation-bound}.
\end{proof}

\subsection{Gaussian error bounds and an explicit upper bound}\label{sec:gaussian-errors}

Theorem~\ref{thm:interpolation} reduces the upper-bound
problem to estimating reconstruction errors at
$x^\star$ and $x^0$.
We first derive an error bound for a single fixed point,
then apply it to these two points after normalization
by the Slater slacks.

\begin{lemma}[Fixed-vector constraint error]
\label{lem:fixed-vector}
Assume $EV_r=0$ and $k\ge r$.
Let $q=k-r+1$ and let $x$ be fixed independently of $S$.
Then
\begin{equation}\label{eq:error-law}
A(T_Sx-x)=E(T_Sx-x)
\overset{d}{=}
\frac{\|V_r^\top x\|_2}{\sqrt Z}\,Eg-Ex,
\end{equation}
where $Z\sim\chi_q^2$ and $g\sim N(0,I_n)$ are independent.
For $0<\delta<1$, with probability at least
$1-\delta-e^{-q/16}$,
\begin{equation}\label{eq:row-error}
\|A(T_Sx-x)\|_\infty
\le \|Ex\|_\infty
+2\|E\|_{2\to\infty}\|V_r^\top x\|_2
\sqrt{\frac{\log(2m/\delta)}{q}}.
\end{equation}
\end{lemma}

\begin{proof}
Let $u=V_r^\top x$. If $u=0$, then $T_Sx=0$
and the error is $-Ex$, so both statements follow.
Otherwise, complete $V_r$ to an orthogonal matrix
$[V_r,V_\perp]$ and set
$G=\sqrt{k}\,SV_r$ and $H=\sqrt{k}\,SV_\perp$.
By rotational invariance, $G$ and $H$ are independent
standard Gaussian matrices.

Since $G$ has full column rank,
$((SV_r)^\top)^\dagger
=\sqrt{k}\,G(G^\top G)^{-1}$.
Moreover,
$S^\top=(V_rG^\top+V_\perp H^\top)/\sqrt{k}$.
Substituting into \eqref{eq:reconstruction} gives
\[
T_Sx=V_ru+V_\perp H^\top G(G^\top G)^{-1}u.
\]

To determine the distribution of the second term,
put $a=G(G^\top G)^{-1}u$.
Conditional on $G$, the vector $a$ is fixed, while
the columns $h_j$ of $H$ are independent
$N(0,I_k)$ vectors. Hence the entries
$h_j^\top a$ of $H^\top a$ are conditionally
independent Gaussian variables with mean zero and
common variance
\[
v(G)=\|a\|_2^2
=u^\top(G^\top G)^{-1}u.
\]
Thus, $H^\top a=\sqrt{v(G)}\,g_\perp$,
where $g_\perp\sim N(0,I_{n-r})$.
Since its conditional distribution does not depend
on $G$, the vector $g_\perp$ is independent of $G$.

We next determine the distribution of $v(G)$.
By the right orthogonal invariance of $G$, we may
assume $u=\|u\|_2e_1$ when computing this distribution.
Writing $G=[g_1,G_2]$, the Schur-complement identity
gives
\[
Z:=\frac{\|u\|_2^2}{v(G)}
=\frac{1}{[(G^\top G)^{-1}]_{11}}
=\|P_{\range(G_2)^\perp}g_1\|_2^2.
\]
Since $g_1$ is standard Gaussian and independent
of $G_2$, its projection onto the orthogonal
complement of the $r-1$ columns of $G_2$
has $k-r+1=q$ Gaussian degrees of freedom.
Therefore $Z\sim\chi_q^2$.
Further details are given in
Appendix~\ref{app:fixed-proof}.

Consequently,
\[
T_Sx\overset{d}{=}
V_ru+\frac{\|u\|_2}{\sqrt Z}V_\perp g_\perp,
\]
where $Z$ and $g_\perp$ are independent.
Since $EV_r=0$, we have
$EV_\perp g_\perp\overset{d}{=}Eg$ for
$g\sim N(0,I_n)$ independent of $Z$.
Subtracting $Ex$ proves \eqref{eq:error-law}.

For the probability bound, each $(Eg)_i$ is
centered Gaussian with variance $\|E_{i\cdot}\|_2^2$.
A Gaussian tail bound and a union bound over the
$m$ constraints give
\[
\|Eg\|_\infty
\le \|E\|_{2\to\infty}
\sqrt{2\log(2m/\delta)}
\]
with probability at least $1-\delta$.
Also, $Z\ge q/2$ with probability at least
$1-e^{-q/16}$. Combining these events with
\eqref{eq:error-law} and the triangle inequality yields
\[
\begin{aligned}
\|A(T_Sx-x)\|_\infty
&\le \|Ex\|_\infty
+\frac{\|u\|_2}{\sqrt Z}\|Eg\|_\infty\\
&\le \|Ex\|_\infty
+2\|E\|_{2\to\infty}\|u\|_2
\sqrt{\frac{\log(2m/\delta)}{q}},
\end{aligned}
\]
which proves \eqref{eq:row-error}.
\end{proof}

The result remains valid at $k=r$, although the
probability bound may be weak when $k$ is close to $r$.
Quantile bounds for this regime are given in
Appendix~\ref{app:quantiles}.

To use Theorem~\ref{thm:interpolation}, we now estimate
the errors at $x^\star$ and $x^0$ relative to the
Slater slacks. Put
\begin{equation}\label{eq:normalized-tail}
\widetilde E=D_0^{-1}E,\qquad q=k-r+1,
\end{equation}
and, for $0<\delta<1$ and $x\in\{x^0,x^\star\}$, define
\begin{equation}\label{eq:ax}
a_x=\|\widetilde Ex\|_\infty
+2\|\widetilde E\|_{2\to\infty}\|V_r^\top x\|_2
\sqrt{\frac{\log(4m/\delta)}{q}}.
\end{equation}
The first term is the deterministic part of the error;
the second bounds its random part.
These quantities provide simultaneous choices of
$\beta_0$ and $\beta_\star$ with a controlled failure
probability.

\begin{corollary}[Rowwise feasibility and value bound]
\label{cor:rowwise}
Assume $EV_r=0$, $k\ge r$, and $0<\delta<1$.
If $a_{x^0}<1$, then, with probability at least
$1-\delta-2e^{-q/16}$, the projected LP is feasible and
\begin{equation}\label{eq:rowwise-value}
\frac{\Delta(S)}{G_0}
\le\frac{2a_{x^\star}}{1-a_{x^0}+a_{x^\star}}.
\end{equation}
The numerator can be replaced by $a_{x^\star}$
if $c\in\range(V_r)$.
\end{corollary}

\begin{proof}
We apply Lemma~\ref{lem:fixed-vector} to the normalized
constraint matrix $\widetilde A=D_0^{-1}A$.
Its residual is $\widetilde E=D_0^{-1}E$, which still
satisfies $\widetilde E V_r=0$.

For each fixed $x\in\{x^0,x^\star\}$, applying
Lemma~\ref{lem:fixed-vector} with failure parameter
$\delta/2$ gives
\[
\begin{aligned}
\|D_0^{-1}A(T_Sx-x)\|_\infty
\le \|\widetilde Ex\|_\infty + 2\|\widetilde E\|_{2\to\infty}
\|V_r^\top x\|_2
\sqrt{\frac{\log(4m/\delta)}{q}} = a_x
\end{aligned}
\]
with probability at least
$1-\delta/2-e^{-q/16}$.

Applying this bound to both $x^0$ and $x^\star$
and using a union bound, we obtain
\[
\begin{aligned}
\|D_0^{-1}A(T_Sx^0-x^0)\|_\infty
&\le a_{x^0},\\
\|D_0^{-1}A(T_Sx^\star-x^\star)\|_\infty
&\le a_{x^\star}
\end{aligned}
\]
simultaneously with probability at least
$1-\delta-2e^{-q/16}$.

Since $a_{x^0}<1$, the assumptions of
Theorem~\ref{thm:interpolation} are satisfied
with $\beta_0=a_{x^0}$ and
$\beta_\star=a_{x^\star}$.
The theorem guarantees feasibility of the projected
LP and yields
\[
\frac{\Delta(S)}{G_0}
\le\frac{2a_{x^\star}}{1-a_{x^0}+a_{x^\star}},
\]
as claimed. If $c\in\range(V_r)$, the improved
bound follows from the corresponding part of
Theorem~\ref{thm:interpolation}.
\end{proof}

Corollary~\ref{cor:rowwise} shows that, for ${k\ge r}$, the objective loss is small when the residual $E$ is small compared with the Slater slacks. Increasing $k$ beyond $r$ only reduces the random part of $a_x$, which decreases as $1/\sqrt{k-r+1}$.

\paragraph{Stable-rank control of reconstruction errors.}
The preceding bound controls constraint errors using
the largest row norm of $\widetilde E$.
We now give a complementary estimate that accounts
for its full spectrum.
For $M\ne0$, define
$\sr(M)=\|M\|_F^2/\|M\|_\op^2$, with $\sr(0)=0$.

\begin{proposition}[Stable-rank error identity and tail]
\label{prop:stable}
Assume $EV_r=0$ and $k\ge r$, and put
$q=k-r+1$ and $\widetilde E=D_0^{-1}E$.
For a fixed point $x$ independent of $S$, write
$u_x=V_r^\top x$ and
$e_x(S)=D_0^{-1}A(T_Sx-x)$.
If $q>2$, then
\begin{equation}\label{eq:stable-moment}
\E\|e_x(S)\|_2^2
=\|\widetilde Ex\|_2^2
+\frac{\|u_x\|_2^2}{q-2}
 \|\widetilde E\|_\op^2\sr(\widetilde E).
\end{equation}
For every $q\ge1$ and $t\ge0$, with probability at least
$1-e^{-q/16}-e^{-t^2/2}$,
\begin{equation}\label{eq:stable-tail}
\|e_x(S)\|_\infty
\le\|e_x(S)\|_2
\le\|\widetilde Ex\|_2
+\sqrt{\frac{2}q}\,\|u_x\|_2\|\widetilde E\|_\op
 \left(\sqrt{\sr(\widetilde E)}+t\right).
\end{equation}
\end{proposition}

The random contribution in \eqref{eq:stable-moment}
depends on the sum of squared singular values of
$\widetilde E$, not just on its largest singular value.
For example, suppose $x\in\range(V_r)$ and
$\widetilde E$ has exactly $s$ nonzero singular values,
all equal to $\varepsilon$.
Then $\widetilde Ex=0$, $\sr(\widetilde E)=s$, and
$\E\|e_x(S)\|_2^2
=\varepsilon^2s\|x\|_2^2/(k-r-1)$ for $k>r+1$.
With $\varepsilon$, $\|x\|_2$, and $k-r$ fixed,
the root mean square error therefore grows as $\sqrt{s}$.

Applying \eqref{eq:stable-tail} at $x^0$ and $x^\star$
gives alternative error bounds for
Theorem~\ref{thm:interpolation}.
The rowwise and stable-rank estimates control the same
normalized errors, but neither uniformly dominates
the other. In the triangle family, $\sr(\widetilde E)=r$,
and the direct $\ell_\infty$ estimate is sharper.

Appendix~\ref{app:stable} provides the proof of
Proposition~\ref{prop:stable} and a quantile version
of its probability bound.
Corollary~\ref{cor:combined} in
Appendix~\ref{app:additional-upper} combines the rowwise
and stable-rank estimates while controlling their joint
failure probability.

\subsection{Affine projections through a feasible point}
\label{sec:affine}

A linear projected subspace passes through the origin,
which need not be feasible. If a feasible point $a$ is
available and fixed independently of $S$, using $a+\LS$
instead guarantees feasibility for every $S$.
Write
\[
v_{S,a}^\star
=\max\{c^\top x:Ax\le b,\ x\in a+\LS\},
\qquad
\Delta_a(S)=v^\star-v_{S,a}^\star.
\]
The substitution $x=a+y$ replaces the constraints by
$Ay\le b-Aa$ and adds the constant $c^\top a$ to the
objective. The optimizer becomes $x^\star-a$, while
the optimal dual multipliers remain unchanged.
Since the additive constant cancels from the gap,
$\Delta_a(S)$ is exactly the objective loss of the
translated LP projected onto $\LS$.

Under the same assumptions, the lower bounds of
Theorem~\ref{thm:lower} apply to $\Delta_a(S)$ with
$V_r^\top x^\star$ replaced by $V_r^\top(x^\star-a)$.

Choosing $a$ to be a Slater point also simplifies the
upper bound. The translated Slater point is the origin,
which is preserved exactly, so only the reconstruction
error at $x^\star-a$ needs to be estimated.

\begin{corollary}[Value bound for an affine projection]
\label{cor:affine-upper}
Let $a$ be a Slater point fixed independently of $S$.
Put $d=x^\star-a$, $D_a=\diag(b-Aa)$, and
$G_a=v^\star-c^\top a>0$.
Then $0\le\Delta_a(S)\le G_a$ for every $S$.

Suppose additionally that $EV_r=0$ and $k\ge r$.
For $0<\delta<1$, set $q=k-r+1$,
$\widetilde E_a=D_a^{-1}E$, and
\begin{equation}\label{eq:affine-error}
h_a=\|\widetilde E_a d\|_\infty
+2\|\widetilde E_a\|_{2\to\infty}\|V_r^\top d\|_2
\sqrt{\frac{\log(2m/\delta)}{q}}.
\end{equation}
With probability at least $1-\delta-e^{-q/16}$,
\begin{equation}\label{eq:affine-value}
\frac{\Delta_a(S)}{G_a}
\le\min\left\{1,\frac{2h_a}{1+h_a}\right\}.
\end{equation}
If $c\in\range(V_r)$, the right-hand side can be replaced
by $h_a/(1+h_a)$.
\end{corollary}

\begin{proof}
Since $a$ is feasible for every affine projected LP,
$c^\top a\le v_{S,a}^\star\le v^\star$, giving
$0\le\Delta_a(S)\le G_a$.

In the translated problem, $d$ is an optimizer and the
origin is a Slater point with slack matrix $D_a$.
Lemma~\ref{lem:fixed-vector}, applied to the fixed vector
$d$ after normalization by these slacks, gives
$\|D_a^{-1}A(T_Sd-d)\|_\infty\le h_a$
with the stated probability.
On this event, Theorem~\ref{thm:interpolation} applies
with $\beta_0=0$ and $\beta_\star=h_a$.
Translating back gives the feasible point
$\widehat x=a+T_Sd/(1+h_a)$ and an objective loss
of at most $2G_a h_a/(1+h_a)$.
Combining this with $\Delta_a(S)\le G_a$ proves
\eqref{eq:affine-value}.
When $c\in\range(V_r)$, the improved bound follows
from the same theorem.
\end{proof}

Here feasibility is guaranteed by the choice of $a$,
without any condition on the reconstruction error.
The probabilistic estimate controls only the objective
loss: a small value of $h_a$ ensures that the projected
optimal value is close to $v^\star$.

\section{Two-sided rank bounds}
\label{sec:window}
In this section, we state two-sided bounds on $\Delta(S)$ around ${k=r}$.
Whereas Sections~\ref{sec:lower} and~\ref{sec:upper} treat ${k<r}$ and ${k\ge r}$ separately, these bounds show how $\Delta(S)$ changes as $k$ crosses $r$.
In Section~\ref{sec:two-sided}, we first give these bounds for a general LP.
In Section~\ref{sec:family-proof}, we then prove the transition on the product-of-triangles family.

\subsection{Two-sided bounds for nearly low-rank LPs}\label{sec:two-sided}

We now combine the results of Sections~\ref{sec:lower}
and~\ref{sec:upper} to compare objective loss below and above
$r$.
Here $r$ is the rank of the approximation $A_r$ in Decomposition~\eqref{eq:rank-reference}, which can be smaller than $\rank(A)$. The following theorem
combines the lower bound of Theorem~\ref{thm:lower}
with the upper bound of Corollary~\ref{cor:rowwise}.

\begin{theorem}[Two-sided bounds around rank $r$]
\label{thm:window}
Let $A_r=U_r\Sigma_rV_r^\top$ be a rank-$r$ truncated SVD
of $A$, and set $E=A-A_r$. Assume
\[
\range(V_r)\subseteq\range(A_J^\top),
\qquad V_r^\top x^\star\ne0,
\]
and let $x^0$ be a Slater point fixed independently of $S$.
Fix $0<\theta<1$ and $0<\delta<1$.
For each fixed integer $1\le k\le n$, the following hold.
\begin{enumerate}
\item \textbf{Below $r$.}
If ${k\le(1-\theta)r}$, then, with probability at least $1-2e^{-\theta r/16}$,
\begin{equation}\label{eq:window-lower}
\Delta(S)\ge
\frac{\mu}{2C_r}\sqrt{\theta}\,
\|V_r^\top x^\star\|_2.
\end{equation}

\item \textbf{Above $r$.}
Let ${k\ge(1+\theta)r}$. Set $q=k-r+1$ and compute $a_x$ from \eqref{eq:ax}
for $x\in\{x^0,x^\star\}$.
If $a_{x^0}<1$, then, with probability at least
$1-\delta-2e^{-q/16}$, the projected LP is feasible and
\[
\frac{\Delta(S)}{G_0}
\le\frac{2a_{x^\star}}{1-a_{x^0}+a_{x^\star}}.
\]
The numerator can be replaced by $a_{x^\star}$
if $c\in\range(V_r)$.
\end{enumerate}
\end{theorem}

\begin{proof}
\emph{Below $r$.}
If $k\le(1-\theta)r$, then ${k<r}$ and $r-k\ge\theta r$.
By Theorem~\ref{thm:lower}, with probability at least
${1-2e^{-(r-k)/16}}$,
\[
\Delta(S)\ge
\frac{\mu}{2C_r}\sqrt{\frac{r-k}{r}}\,
\|V_r^\top x^\star\|_2
\ge
\frac{\mu\sqrt{\theta}}{2C_r}
\|V_r^\top x^\star\|_2,
\]
where the second inequality follows from ${(r-k)/r\ge\theta}$.
Since ${r-k\ge\theta r}$, the probability ${1-2e^{-(r-k)/16}}$ is at least ${1-2e^{-\theta r/16}}$, the probability in item~1.

\emph{Above $r$.}
If $k\ge(1+\theta)r$, then ${k\ge r}$, and the truncated SVD ensures
$EV_r=0$, as noted after Decomposition~\eqref{eq:rank-reference}. Hence the assumptions of Corollary~\ref{cor:rowwise}
hold, giving, whenever $a_{x^0}<1$,
\[
\frac{\Delta(S)}{G_0}
\le\frac{2a_{x^\star}}{1-a_{x^0}+a_{x^\star}}
\]
with probability at least $1-\delta-2e^{-q/16}$,
where $q=k-r+1$.
If $c\in\range(V_r)$, the improved bound follows
from the same corollary.
\end{proof}

Theorem~\ref{thm:window} suggests choosing $k$ slightly above $r$. With high probability, the objective loss is bounded away from zero for ${k\le(1-\theta)r}$, whereas for ${k\ge(1+\theta)r}$ the ratio $\Delta(S)/G_0$ is at most ${2a_{x^\star}/(1-a_{x^0})}$, which is small when $a_{x^\star}$ is small compared with ${1-a_{x^0}}$.

When $A$, $b$ and $c$ are fixed, the right-hand side of Inequality~\eqref{eq:window-lower} is a positive constant that does not depend on $S$. To make the role of the
spectral tail explicit, suppose $r<\rank(A)$ and put
$\varepsilon=\|E\|_\op=\sigma_{r+1}(A)$ and
$\tau=\min_i s_i^0>0$. For $k\ge r$ and
$x\in\{x^0,x^\star\}$, Definition~\eqref{eq:ax} and the bounds ${\|\widetilde Ex\|_\infty\le\varepsilon\|x\|_2/\tau}$ and ${\|\widetilde E\|_{2\to\infty}\le\varepsilon/\tau}$ give
\[
a_x\le\frac{\varepsilon}{\tau}
\left(\|x\|_2+2\|V_r^\top x\|_2
\sqrt{\frac{\log(4m/\delta)}{k-r+1}}\right).
\]
This inequality shows how the upper bound depends on the singular value ${\sigma_{r+1}(A)}$, on the smallest slack $\tau$ of the Slater point $x^0$, and on the norms of $x^0$ and $x^\star$.

Consider now a sequence of LPs, one for each value of $r$.
Dividing Inequality~\eqref{eq:window-lower} by $G_0$ shows that the lower bound on $\Delta(S)/G_0$ stays
bounded away from zero if
\[
\frac{\mu\|V_r^\top x^\star\|_2}{C_rG_0}
\]
stays bounded away from zero.
The upper bound on $\Delta(S)/G_0$ in item~2 of Theorem~\ref{thm:window} is at most ${2a_{x^\star}/(1-a_{x^0})}$, so it tends to zero if
$a_{x^\star}\to0$ while $a_{x^0}\le1-\gamma$
for some fixed $\gamma>0$.
Fix $\theta$, let ${r\to\infty}$, and choose ${\delta=\delta_r\to0}$.
If both conditions hold with this choice, then $\Delta(S)/G_0$ is bounded away from zero with probability tending to one for ${k\le(1-\theta)r}$, and tends to zero in probability for ${k\ge(1+\theta)r}$.
These conditions involve the geometry of the LP
as well as its low-rank approximation.

The appendices give two variants of item~2 of Theorem~\ref{thm:window}.
In Corollary~\ref{cor:combined}, each error bound $a_x$ of Definition~\eqref{eq:ax} is replaced by the minimum of two error bounds, one of which uses the stable rank of $\widetilde E$.
In Appendix~\ref{app:quantiles}, chi-square quantiles replace a factor of $a_x$, for $k$ close to $r$.

\subsection{The product-of-triangles example revisited}
\label{sec:family-proof}

We return to the example in Section~\ref{sec:family-definition},
where exact preservation was shown to require the
full rank $2r$. Recall that LP~\eqref{eq:triangles} depends on the parameters ${r\ge2}$ and ${0<\varepsilon\le1}$, and that its unique optimizer is $(\one,0)$, with optimal value ${v^\star=r}$.
We now quantify the relative loss $\Delta(S)/r$
and show that approximate preservation can occur near $r$.

Write $S=[S_u,S_v]\in\R^{k\times2r}$, so that the points of $\LS$ are ${(S_u^\top z,S_v^\top z)}$ with ${z\in\R^k}$.
Optimality requires $u=\one$. For ${k<r}$, almost surely no point of $\LS$ has ${u=\one}$.
At a feasible point, the constraints ${-1\le u_i\le1}$ give ${1-u_i\ge(1-u_i)^2/2}$, so the objective loss ${r-\one^\top u}$ is at least ${\|\one-u\|_2^2/2}$.
For ${k\ge r}$, almost surely some point of $\LS$ has ${u=\one}$, and dividing this point by a number larger than one restores feasibility.
The following theorem quantifies these two cases.

\begin{theorem}[A quantitative transition on the triangle family]
\label{thm:triangles}
For the LP \eqref{eq:triangles} and Gaussian $S=[S_u,S_v]$,
the following hold.
\begin{enumerate}[label=\textup{(\roman*)},leftmargin=2em]
\item \textbf{Below $r$.}
If $k\le(1-\theta)r$, where $0<\theta<1$, then,
with probability at least $1-2e^{-\theta r/16}$,
\begin{equation}\label{eq:triangle-low}
\frac{\Delta(S)}r\ge\frac{\theta}{8}.
\end{equation}

\item \textbf{Above $r$.}
If $(1+\theta)r\le k\le2r$, where $\theta>0$, then,
for any $0<\delta<1$, with probability at least
$1-\delta-e^{-\theta r/16}$,
\begin{equation}\label{eq:triangle-high}
\frac{\Delta(S)}r
\le2\varepsilon\sqrt{\frac{\log(2r/\delta)}{\theta}}.
\end{equation}
\end{enumerate}
These estimates follow from more precise bounds for
each realization of $S$.
For $k<r$, every realization satisfies
\begin{equation}\label{eq:triangle-low-det}
\frac{\Delta(S)}r
\ge\frac{1}{2r}\dist\!\left(\one,\range(S_u^\top)\right)^2.
\end{equation}
For $k\ge r$, put $\zeta=(S_u^\top)^\dagger\one$ and
$\eta=\varepsilon\|S_v^\top\zeta\|_\infty$.
Almost surely,
\begin{equation}\label{eq:triangle-high-det}
\frac{\Delta(S)}r\le\frac{\eta}{1+\eta},
\qquad
\eta\overset{d}{=}
\varepsilon\sqrt r\,\frac{\|g\|_\infty}{\sqrt Z},
\end{equation}
where $g\sim N(0,I_r)$ and $Z\sim\chi_{k-r+1}^2$
are independent.
\end{theorem}

\begin{proof}
\emph{Below $r$.}
For any feasible point $(u,v)$ of the projected LP,
we have $u\in\range(S_u^\top)$ and $0\le1-u_i\le2$ by the constraints of LP~\eqref{eq:triangles}.
Multiplying ${1-u_i\le2}$ by ${1-u_i\ge0}$ gives $1-u_i\ge(1-u_i)^2/2$, so
\[
r-\one^\top u
=\sum_{i=1}^r(1-u_i)
\ge\frac{1}{2}\|\one-u\|_2^2
\ge\frac{1}{2}\dist\!\left(\one,\range(S_u^\top)\right)^2.
\]
Thus, the bounds ${-1\le u_i\le1}$ give a lower estimate in terms
of the squared error in $u$.
Applying this inequality at an optimizer of the projected LP, for which ${r-\one^\top u=v^\star-v_S^\star=\Delta(S)}$, and dividing
by $r$ shows that Inequality~\eqref{eq:triangle-low-det} holds.

For $k<r$, the distance equals $\|P_{\ker S_u}\one\|_2$, because $\ker S_u$ is the orthogonal complement of $\range(S_u^\top)$ in $\R^r$.
Since $\ker S_u$ is a Haar-distributed subspace of dimension
$r-k$ and $\|\one\|_2^2=r$, Lemma~\ref{lem:haar} with ${L=\ker S_u}$, ${d=r}$, ${q=r-k}$ and ${a=\one}$ gives
$\dist(\one,\range(S_u^\top))^2\ge(r-k)/4$
with probability at least $1-2e^{-(r-k)/16}$.
Inequality~\eqref{eq:triangle-low-det} then gives ${\Delta(S)/r\ge(r-k)/(8r)}$.
Since ${r-k\ge\theta r}$, this shows that Inequality~\eqref{eq:triangle-low} holds, and the probability is at least ${1-2e^{-\theta r/16}}$.

\emph{Above $r$.}
For $k\ge r$, the matrix $S_u$ has full column rank almost surely.
Hence $S_u^\top$ has full row rank, and $\zeta=(S_u^\top)^\dagger\one$ satisfies
$S_u^\top\zeta=\one$.
By Equation~\eqref{eq:triangle-spectrum}, the $r$ largest singular values of $A_\varepsilon$ equal $\sqrt3$, and their right singular vectors span the $u$-coordinates, so we may take ${V_r=(I_r,0)^\top}$.
Then ${SV_r=S_u}$ and ${V_r^\top x^\star=\one}$, and Definition~\eqref{eq:reconstruction} gives the reconstructed point
$T_Sx^\star={S^\top\zeta=}(\one,S_v^\top\zeta)\in\LS$.
It has the desired $u$-coordinates, but its $v$-coordinates
may violate the first two constraints for each $i$.

By definition of $\eta$, the left-hand sides of these
constraints are at most $1+\eta$, since ${u_i\pm\varepsilon v_i\le1+\varepsilon|(S_v^\top\zeta)_i|\le1+\eta}$ at this point.
Dividing this point by ${1+\eta}$ therefore gives the feasible
point $\widehat x=(\one,S_v^\top\zeta)/(1+\eta)$, which belongs to $\LS$ and satisfies ${-u_i=-1/(1+\eta)\le1}$.
This is the case ${x^0=0}$ described before
Theorem~\ref{thm:interpolation}, with the origin as
the Slater point and ${\beta_\star=\eta}$.
Its objective value is $r/(1+\eta)$, so
$v_S^\star\ge r/(1+\eta)$ and
$\Delta(S)/r\le\eta/(1+\eta)$.

The Gaussian reconstruction formula in
Appendix~\ref{app:fixed-proof}, that is, Identity~\eqref{eq:reconstruction-law} with ${x=x^\star}$ and ${\|V_r^\top x^\star\|_2=\sqrt r}$, gives
$S_v^\top\zeta\overset{d}{=}\sqrt r\,g/\sqrt Z$,
which shows that the distributional identity in
Relations~\eqref{eq:triangle-high-det} holds.
Set $q=k-r+1$.
The chi-square tail bound of \citet{laurent2000adaptive}, applied as in the proof of Lemma~\ref{lem:haar}, gives ${Z\ge q/2}$ with probability at least ${1-e^{-q/16}}$.
The Gaussian tail bound ${\Prob\{|g_i|>t\}\le2e^{-t^2/2}}$ and a union bound over the $r$ entries of $g$ give ${\|g\|_\infty\le\sqrt{2\log(2r/\delta)}}$ with probability at least ${1-\delta}$.
These two bounds hold together with probability at least
$1-\delta-e^{-q/16}$.
Consequently,
$\eta\le2\varepsilon\sqrt{r\log(2r/\delta)/q}$
with at least the same probability.
Since $q\ge\theta r$, which also gives ${e^{-q/16}\le e^{-\theta r/16}}$, and $\eta/(1+\eta)\le\eta$, Inequality~\eqref{eq:triangle-high} holds.
\end{proof}

The lower bound does not depend on $\varepsilon$,
whereas the upper bound is proportional to $\varepsilon$.
To make the resulting transition precise, fix
$0<\theta<1$ and let $r\to\infty$ with ${\varepsilon=\varepsilon_r}$ satisfying
$0<\varepsilon_r\le1$ and
$\varepsilon_r\sqrt{\log r}\to0$.
For every sequence of positive integers ${k_r\le(1-\theta)r}$, the relative loss is at least
$\theta/8$ with probability tending to one.
For every sequence with ${(1+\theta)r\le k_r\le2r}$,
taking $\delta=r^{-2}$ in Inequality~\eqref{eq:triangle-high}
shows that the relative loss tends to zero in probability.
Indeed, the right-hand side of Inequality~\eqref{eq:triangle-high} becomes ${2\varepsilon_r\sqrt{(\log2+3\log r)/\theta}}$, which tends to zero, and the probability ${1-r^{-2}-e^{-\theta r/16}}$ tends to one.

This completes the distinction introduced in
Section~\ref{sec:family-definition}.
For every $\varepsilon_r>0$, the true rank remains $2r$,
and exact preservation fails almost surely for $k<2r$.
Approximate preservation, however, has a transition near
$r$ under the stated decay condition on $\varepsilon_r$.
For every fixed $\theta$, the bounds locate this transition between ${k=(1-\theta)r}$ and ${k=(1+\theta)r}$.
They do not give the smallest interval of values of $k$ that contains the transition.

If we set ${\varepsilon=0}$ in LP~\eqref{eq:triangles}, the constraints no longer involve the variables
$v$, and the constraint matrix has rank $r$.
The feasible set is then ${[-1,1]^r\times\R^r}$, which is unbounded, but the optimal
value remains $r$.
Theorem~\ref{thm:exact} then gives exact preservation for $k\ge r$.

\section{Numerical illustration}\label{sec:experiments}
The experiments compare the analytic bounds with solutions of the product-of-triangles LP. They use $r=60$, tail levels $\varepsilon\in\{10^{-3},10^{-2},10^{-1}\}$, and
\[
 k/r\in\{0.5,0.75,0.9,1,1.1,1.25,1.5,1.75,2\}.
\]
For each dimension, $60$ independently generated matrices are reused across the three tail levels, giving $1620$ projected LPs. The reported quantity is $\Delta(S)/r$, matching Theorem~\ref{thm:triangles}.

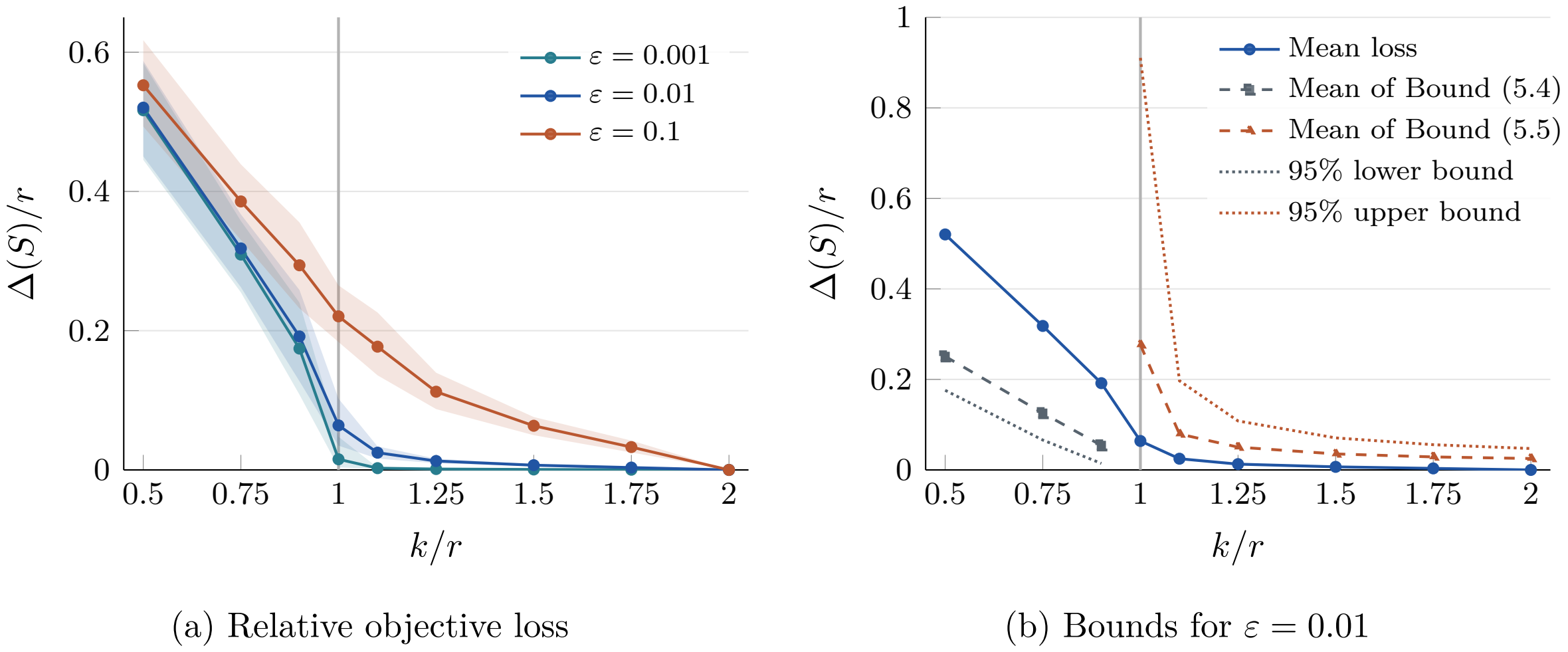
\begin{figure}[htbp]
\centering
\begin{minipage}[t]{0.49\linewidth}
\centering
\begin{tikzpicture}
\begin{axis}[triangleaxis, ymax=0.65,
  legend style={at={(0.97,0.97)}, anchor=north east}]
\addplot[gray!60, forget plot] coordinates {(1,0) (1,0.65)};
\addplot[fill=figA, fill opacity=0.15, draw=none, forget plot] coordinates {(0.5,0.58425) (0.75,0.35758) (0.9,0.24045) (1,0.04768) (1.1,0.00348) (1.25,0.00165) (1.5,0.00083) (1.75,0.00043) (2,0) (2,0) (1.75,0.00025) (1.5,0.00053) (1.25,0.00097) (1.1,0.00164) (1,0.00372) (0.9,0.10814) (0.75,0.25499) (0.5,0.44542)} -- cycle;
\addplot[fill=figB, fill opacity=0.15, draw=none, forget plot] coordinates {(0.5,0.58752) (0.75,0.3671) (0.9,0.25846) (1,0.10241) (1.1,0.03383) (1.25,0.0162) (1.5,0.00821) (1.75,0.00434) (2,0) (2,0) (1.75,0.00254) (1.5,0.00529) (1.25,0.0096) (1.1,0.0162) (1,0.03485) (0.9,0.12738) (0.75,0.26247) (0.5,0.45042)} -- cycle;
\addplot[fill=figC, fill opacity=0.15, draw=none, forget plot] coordinates {(0.5,0.61735) (0.75,0.43892) (0.9,0.35553) (1,0.2651) (1.1,0.22619) (1.25,0.13963) (1.5,0.07599) (1.75,0.04215) (2,0) (2,0) (1.75,0.02507) (1.5,0.04989) (1.25,0.08737) (1.1,0.13586) (1,0.1837) (0.9,0.23199) (0.75,0.33035) (0.5,0.49319)} -- cycle;
\addplot[figA, mark=*] coordinates {(0.5,0.5166) (0.75,0.30932) (0.9,0.17432) (1,0.01532) (1.1,0.00254) (1.25,0.0013) (1.5,0.00069) (1.75,0.00034) (2,0)};
\addlegendentry{$\varepsilon=0.001$}
\addplot[figB, mark=*] coordinates {(0.5,0.52034) (0.75,0.31816) (0.9,0.19171) (1,0.06397) (1.1,0.02477) (1.25,0.01282) (1.5,0.00681) (1.75,0.0034) (2,0)};
\addlegendentry{$\varepsilon=0.01$}
\addplot[figC, mark=*] coordinates {(0.5,0.55249) (0.75,0.38563) (0.9,0.29394) (1,0.2206) (1.1,0.17703) (1.25,0.11233) (1.5,0.06343) (1.75,0.03282) (2,0)};
\addlegendentry{$\varepsilon=0.1$}
\end{axis}
\end{tikzpicture}
\par\smallskip{\small (a) Relative objective loss}
\end{minipage}\hfill
\begin{minipage}[t]{0.49\linewidth}
\centering
\begin{tikzpicture}
\begin{axis}[triangleaxis, ymax=1,
  legend style={at={(axis cs:1.17,0.99)}, anchor=north west}]
\addplot[gray!60, forget plot] coordinates {(1,0) (1,1)};
\addplot[figB, mark=*] coordinates {(0.5,0.52034) (0.75,0.31816) (0.9,0.19171) (1,0.06397) (1.1,0.02477) (1.25,0.01282) (1.5,0.00681) (1.75,0.0034) (2,0)};
\addlegendentry{Mean loss}
\addplot[figGray, dashed, mark=square*] coordinates {(0.5,0.25093) (0.75,0.12547) (0.9,0.05425)};
\addlegendentry{Mean of Bound~\eqref{eq:triangle-low-det}}
\addplot[figC, dashed, mark=triangle*] coordinates {(1,0.27633) (1.1,0.0794) (1.25,0.05038) (1.5,0.03535) (1.75,0.02873) (2,0.02523)};
\addlegendentry{Mean of Bound~\eqref{eq:triangle-high-det}}
\addplot[figGray, densely dotted, thick] coordinates {(0.5,0.176) (0.75,0.06606) (0.9,0.0144)};
\addlegendentry{95\% lower bound}
\addplot[figC, densely dotted, thick] coordinates {(1,0.91053) (1.1,0.19701) (1.25,0.10822) (1.5,0.07077) (1.75,0.05577) (2,0.04728)};
\addlegendentry{95\% upper bound}
\end{axis}
\end{tikzpicture}
\par\smallskip{\small (b) Bounds for $\varepsilon=0.01$}
\end{minipage}
\caption{Product-of-triangles family with $r=60$. (a) Mean relative losses and empirical 10--90\% quantiles. (b) Observed means, means of the realization-dependent bounds, and 95\% probability bounds for $\varepsilon=0.01$. The constructive upper bound applies for $k\ge r$ and the nontrivial lower bound for $k<r$. The vertical line marks ${k=r}$}\label{fig:triangles}
\end{figure}

\begin{table}[htbp]
\centering
\caption{Relative losses for $\varepsilon=0.01$ and $r=60$, with 60 realizations per row. ``Lower'' and ``Upper'' are means of the realization-dependent bounds. The trivial bounds $0$ and $1$ fill the opposite regimes. Tiny values displayed as zero are numerical zeros}\label{tab:triangles}
\small
\begin{tabular}{@{}rrrrrr@{}}\toprule
$k/r$ & Mean loss & 10\% quantile & 90\% quantile & Lower & Upper\\\midrule
0.50 & 0.52034 & 0.45042 & 0.58752 & 0.25093 & 1.00000\\
0.75 & 0.31816 & 0.26247 & 0.36710 & 0.12547 & 1.00000\\
0.90 & 0.19171 & 0.12738 & 0.25846 & 0.05425 & 1.00000\\
1.00 & 0.06397 & 0.03485 & 0.10241 & 0.00000 & 0.27633\\
1.10 & 0.02477 & 0.01620 & 0.03383 & 0.00000 & 0.07940\\
1.25 & 0.01282 & 0.00960 & 0.01620 & 0.00000 & 0.05038\\
1.50 & 0.00681 & 0.00529 & 0.00821 & 0.00000 & 0.03535\\
1.75 & 0.00340 & 0.00254 & 0.00434 & 0.00000 & 0.02873\\
2.00 & 0.00000 & 0.00000 & 0.00000 & 0.00000 & 0.02523\\\bottomrule
\end{tabular}
\end{table}

Figure~\ref{fig:triangles} and Table~\ref{tab:triangles} distinguish the two regimes. Below $r$, the loss remains appreciable even for a small tail. Above $r$, decreasing the tail makes the loss small, although exact preservation occurs only at the full rank $2r$. The constructive upper bound need not be zero at $k=2r$: it analyzes a particular feasible candidate, not the optimizer of the projected LP.

The ribbons in the figure are sample quantiles, not confidence intervals for a mean. The probability curves use the beta and chi-square quantile bounds in Appendix~\ref{app:quantiles}, with failure probability $0.05$ for one random matrix rather than a simultaneous guarantee over all runs. Solver settings and finite identity checks are recorded in Appendix~\ref{app:computation}. These floating-point experiments illustrate the analytically proved results.

\section{Discussion}\label{sec:discussion}
The rank of the constraint matrix suffices for exact preservation because the LP depends only on row-space coordinates. Approximate preservation requires more. On the lower side, positive optimal multipliers and the geometry of their constraint rows convert missing coordinates into a quantitative loss. On the upper side, the normalized residual and an available Slater margin determine whether reference-coordinate reconstruction can be made feasible at small objective cost.

For the triangle family, a stronger lower bound based on squared coordinate error, together with feasible reconstruction, establishes a transition near $r$. In general, a decreasing spectral tail can be offset by deteriorating active-constraint constants, a vanishing reference component of the optimizer, or shrinking feasibility margins. Stable rank adds information about the residual energy, but does not by itself determine the useful projected dimension.

The estimates apply to fixed LP data and Gaussian restrictions; their fixed-vector laws do not cover reference points selected after observing the matrix. They concern projected optimal values, not a guaranteed improvement in solution time. Further questions include bounds based on the geometry of near-optimal feasible points, analogous constraint-error estimates for other matrix distributions, and classes of LPs with uniform control of the active-constraint and feasibility constants. These are the quantities needed to turn a rank comparison into a uniform approximation guarantee.

\appendix
\section{Gaussian estimates}\label{app:gaussian}
\subsection{The size of a Haar projection}\label{app:haar}
The lower bounds use the following fixed-vector statement. Its distribution follows by normalizing a Gaussian vector and splitting its coordinates.

\begin{lemma}[Haar projection law and lower tail]\label{lem:haar}
Let $L$ be a Haar $q$-dimensional subspace of $\R^d$, with $1\le q<d$, and let $a\ne0$ be fixed. Then
\begin{equation}\label{eq:beta-law}
 \frac{\|P_La\|_2^2}{\|a\|_2^2}
 \sim\operatorname{Beta}\!\left(\frac{q}{2},\frac{d-q}{2}\right)
 \overset d=\frac{X}{X+Y},
 \qquad X\sim\chi_q^2,\quad Y\sim\chi_{d-q}^2
\end{equation}
with independent $X,Y$. In particular,
\[
 \E\|P_La\|_2^2=\frac{q}d\|a\|_2^2.
\]
With probability at least $1-2e^{-q/16}$,
\begin{equation}\label{eq:haar-lower}
 \|P_La\|_2\ge\frac{1}{2}\sqrt{q/d}\,\|a\|_2.
\end{equation}
The lower-tail assertion also holds for $a=0$.
\end{lemma}
\begin{proof}
By rotational invariance, take $a=\|a\|_2e_1$ and represent $L$ by the first $q$ columns of a Haar orthogonal matrix. The first row of that matrix is uniform on the sphere and has the law $g/\|g\|_2$ for $g\sim N(0,I_d)$. Splitting its squared coordinates after $q$ gives \eqref{eq:beta-law}. Symmetry of the $d$ squared coordinates gives the mean.

For the lower tail, the chi-square inequalities of \citet{laurent2000adaptive} imply that
\[
 X\ge q-2\sqrt{qt},\qquad X+Y\le d+2\sqrt{dt}+2t
\]
hold together with probability at least $1-2e^{-t}$. Set $t=q/16$. Then $X\ge q/2$ and, because $q\le d$, $X+Y\le2d$. Thus $X/(X+Y)\ge q/(4d)$, proving \eqref{eq:haar-lower}. Independence between the two tail events is not needed.
\end{proof}

\subsection{The fixed-vector reconstruction law}\label{app:fixed-proof}
We prove the distributional assertion in Lemma~\ref{lem:fixed-vector}, including the independence of the Gaussian vector and the inverse-Gram scale. Complete $V_r$ to an orthogonal matrix $[V_r,V_\perp]$ and put
\[
 G=\sqrt{k}\,SV_r\in\R^{k\times r},\qquad
 H=\sqrt{k}\,SV_\perp\in\R^{k\times(n-r)},\qquad u=V_r^\top x.
\]
The matrices $G$ and $H$ are independent and standard Gaussian. Almost surely, $G$ has full column rank for $k\ge r$. The minimum-norm solution of $(SV_r)^\top\zeta=u$ is
\[
 \zeta=\sqrt{k}\,G(G^\top G)^{-1}u.
\]
It solves the equations and lies in $\range(G)$, the orthogonal complement of the kernel of $G^\top$. Multiplying by $S^\top$ yields the block formula
\begin{equation}\label{eq:block-formula}
 T_Sx=V_ru+V_\perp H^\top G(G^\top G)^{-1}u.
\end{equation}
If $u=0$, then $T_Sx=0$. Assume $u\ne0$ and set $a=G(G^\top G)^{-1}u$. Conditional on $G$, the entries of $H^\top a$ are independent centered Gaussians with variance
\[
 \|a\|_2^2=u^\top(G^\top G)^{-1}u.
\]
The normalized vector $g_\perp=H^\top a/\|a\|_2$ is therefore standard Gaussian in $\R^{n-r}$. Its conditional distribution is independent of $G$, so $g_\perp$ is independent of $G$.

Right orthogonal invariance of $G$ allows $u$ to be replaced by $\|u\|_2e_1$ when finding the distribution of the quadratic form. Write $G=[g_1,G_2]$. The Schur-complement identity gives
\[
 \bigl[(G^\top G)^{-1}\bigr]_{11}
 =\frac{1}{\|P_{\range(G_2)^\perp}g_1\|_2^2}.
\]
For $r=1$, $G_2$ has no columns and the projector is the identity. In all cases, conditional on $G_2$, the denominator has a chi-square distribution with
$k-(r-1)=k-r+1=q$ degrees of freedom. Hence
\[
 Z:=\frac{\|u\|_2^2}{u^\top(G^\top G)^{-1}u}\sim\chi_q^2.
\]
Since $Z$ is a function of $G$, it is independent of $g_\perp$. Equation~\eqref{eq:block-formula} therefore becomes
\begin{equation}\label{eq:reconstruction-law}
 T_Sx\overset d=V_ru+\frac{\|u\|_2}{\sqrt Z}V_\perp g_\perp.
\end{equation}
Under $EV_r=0$, one has $EV_\perp g_\perp\overset d=Eg$ for a standard Gaussian $g\in\R^n$ independent of $Z$. Subtracting $Ex$ from $ET_Sx$ proves \eqref{eq:error-law}.

The chi-square lower tail gives $\Prob\{Z<q/2\}\le e^{-q/16}$. A Gaussian tail and a union bound over rows give
\[
 \Prob\!\left\{\|Eg\|_\infty>
 \|E\|_{2\to\infty}\sqrt{2\log(2m/\delta)}\right\}\le\delta.
\]
Their intersection yields \eqref{eq:row-error}. The derivation holds for every $q\ge1$, including $k=r$. The variables in a distributional representation are copies of the corresponding laws; this does not assert independence of reconstructions of different fixed vectors.

\subsection{Quantile bounds near the rank endpoint}\label{app:quantiles}
Let $z_{q,\eta}>0$ denote the lower chi-square quantile, defined by
\[
 \Prob\{\chi_q^2\le z_{q,\eta}\}=\eta,
 \qquad q\ge1,\quad 0<\eta<1.
\]
In Lemma~\ref{lem:fixed-vector}, replace the factor
$2\sqrt{\log(2m/\delta)/q}$ by
\begin{equation}\label{eq:single-quantile}
 \sqrt{\frac{2\log(4m/\delta)}{z_{q,\delta/2}}}.
\end{equation}
The resulting error bound holds with probability at least $1-\delta$. This follows by assigning failure probability $\delta/2$ to the Gaussian maximum and $\delta/2$ to the lower chi-square event.

For the two-point bound in Corollary~\ref{cor:rowwise}, replace the factor
$2\sqrt{\log(4m/\delta)/q}$ in both definitions of $a_x$ by
\begin{equation}\label{eq:two-quantile}
 \sqrt{\frac{2\log(8m/\delta)}{z_{q,\delta/4}}}.
\end{equation}
A union bound over the two points gives probability at least $1-\delta$. These statements remain useful when the simpler exponential lower bound on probability is nonpositive.

For the triangle family, the deterministic lower bound \eqref{eq:triangle-low-det} and the beta law give, when $k<r$, the $1-\delta$ lower bound
\begin{equation}\label{eq:triangle-beta-quantile}
 \frac{\Delta(S)}r\ge\frac{1}{2}
  B^{-1}_{(r-k)/2,k/2}(\delta),
\end{equation}
where $B^{-1}_{a,b}$ is a beta quantile. For $k\ge r$, set
\begin{equation}\label{eq:triangle-chi-quantile}
 h=\varepsilon\sqrt{\frac{2r\log(4r/\delta)}{z_{k-r+1,\delta/2}}}.
\end{equation}
The $1-\delta$ upper bound is $\Delta(S)/r\le h/(1+h)$. It follows from \eqref{eq:triangle-high-det} by the same division of the failure probability. These are the finite-dimensional probability bounds used in Figure~\ref{fig:triangles}.

\subsection{Operator estimates}\label{app:operator}
The supplementary bounds also use Gaussian singular-value estimates. For $t\ge0$, define
\begin{align}
 L_{n,k}(t)&=1+\sqrt{n/k}+t/\sqrt k,\label{eq:L}\\
 \alpha_{r,k}(t)&=1-\sqrt{r/k}-t/\sqrt k,\label{eq:alpha}\\
 \gamma_{r,k}(t)&=\sqrt{r/k}-1-t/\sqrt k.\label{eq:gamma}
\end{align}
\begin{proposition}[Gaussian singular values]\label{prop:gaussian-operator}
For fixed orthonormal $V_r$, each of the following holds with probability at least $1-e^{-t^2/2}$:
\begin{align*}
 \|S\|_\op&\le L_{n,k}(t),\\
 \sigma_{\min}(SV_r)&\ge\alpha_{r,k}(t) &&(k\ge r),\\
 \sigma_{\min}^{+}(SV_r)&\ge\gamma_{r,k}(t) &&(k<r).
\end{align*}
Here $\sigma_{\min}^{+}$ is the smallest positive singular value. For $k<r$, the kernel of $SV_r$ has dimension $r-k$ almost surely.
\end{proposition}
\begin{proof}
Apply the Gaussian extremal singular-value bounds of \citet{davidson2001local} to $\sqrt{k}S$, $\sqrt{k}SV_r$, and, for the wide case, its transpose. Orthogonal invariance makes their entries standard Gaussian. Almost-sure full rank follows from absolute continuity.
\end{proof}

\section{Proofs and additional upper bounds}
\label{app:additional-upper}

We prove the stable-rank estimates from Section~\ref{sec:upper},
give their quantile form, and combine them with the rowwise
bounds. We also provide an operator-norm estimate for a
general rank-$r$ reference without the condition $EV_r=0$.

\subsection{Proof of the stable-rank estimates}
\label{app:stable}

\begin{proof}[Proof of Proposition~\ref{prop:stable}]
The normalized version of \eqref{eq:error-law} gives
\[
e_x(S)\overset{d}{=}
\frac{\|u_x\|_2}{\sqrt Z}\,\widetilde Eg-\widetilde Ex,
\qquad
Z\sim\chi_q^2,\quad g\sim N(0,I_n),
\]
where $g$ and $Z$ are independent.

For $q>2$, we have $\E[Z^{-1}]=1/(q-2)$ and
$\E\|\widetilde Eg\|_2^2=\|\widetilde E\|_F^2$.
The random term is centered, so the cross term vanishes
when expanding the squared norm. Hence
\[
\E\|e_x(S)\|_2^2
=\|\widetilde Ex\|_2^2
+\frac{\|u_x\|_2^2}{q-2}\|\widetilde E\|_F^2.
\]
Using
$\|\widetilde E\|_F^2
=\|\widetilde E\|_\op^2\sr(\widetilde E)$
proves \eqref{eq:stable-moment}.

For the tail bound, the function
$g\mapsto\|\widetilde Eg\|_2$ is
$\|\widetilde E\|_\op$-Lipschitz and has expectation
at most $\|\widetilde E\|_F$.
Gaussian concentration therefore gives
\[
\|\widetilde Eg\|_2
\le\|\widetilde E\|_\op
   \left(\sqrt{\sr(\widetilde E)}+t\right)
\]
with probability at least $1-e^{-t^2/2}$.
Also, $Z\ge q/2$ with probability at least $1-e^{-q/16}$.
Combining these events with the triangle inequality and
$\|e_x(S)\|_\infty\le\|e_x(S)\|_2$
proves \eqref{eq:stable-tail}.
\end{proof}

\paragraph{Quantile form.}
Let $z_{q,\eta}>0$ be the lower chi-square quantile
defined in Appendix~\ref{app:quantiles}.
Replacing the event $Z\ge q/2$ by $Z\ge z_{q,\eta}$
in the proof replaces the factor $\sqrt{2/q}$ in
\eqref{eq:stable-tail} by $1/\sqrt{z_{q,\eta}}$.
The resulting bound holds with probability at least
$1-\eta-e^{-t^2/2}$ for every $q\ge1$,
$0<\eta<1$, and $t\ge0$.
In particular, it applies at $k=r$, whereas the
second-moment identity requires $k>r+1$.

\paragraph{Normalization.}
Under positive row scaling of the LP, the normalized
residual $\widetilde E$ is unchanged when the reference
is scaled with the data.
One compatible choice is to truncate $D_0^{-1}A$
and then undo the row scaling.
In that case, $\widetilde E$ is the spectral residual
of the normalized constraint matrix.

\subsection{Combining rowwise and stable-rank estimates}

Both estimates control the normalized errors needed
in Theorem~\ref{thm:interpolation}.
The following result allows their minimum to be used
at each of $x^0$ and $x^\star$, with an explicit bound
on the joint failure probability.

\begin{corollary}[Combined upper bound]
\label{cor:combined}
Assume $EV_r=0$ and $k\ge r$, and let $x^0$ be a
Slater point fixed independently of $S$.
Put $\widetilde E=D_0^{-1}E$ and $q=k-r+1$.
For $0<\delta<1$ and $x\in\{x^0,x^\star\}$,
write $u_x=V_r^\top x$ and define
\begin{align}
a_x^{\mathrm{row}}
&=\|\widetilde Ex\|_\infty
+2\|\widetilde E\|_{2\to\infty}\|u_x\|_2
 \sqrt{\frac{\log(8m/\delta)}q},
\label{eq:combined-row}\\
a_x^{\mathrm{sr}}
&=\|\widetilde Ex\|_2
+\sqrt{\frac{2}q}\,\|\widetilde E\|_\op\|u_x\|_2
 \left(\sqrt{\sr(\widetilde E)}
       +\sqrt{2\log(4/\delta)}\right),
\label{eq:combined-sr}\\
\bar a_x
&=\min\{a_x^{\mathrm{row}},a_x^{\mathrm{sr}}\}.
\label{eq:combined-min}
\end{align}
If $\bar a_{x^0}<1$, then, with probability at least
$1-\delta-2e^{-q/16}$, the projected LP is feasible and
\begin{equation}\label{eq:combined-value}
\frac{\Delta(S)}{G_0}
\le
\frac{2\bar a_{x^\star}}{1-\bar a_{x^0}+\bar a_{x^\star}}.
\end{equation}
If $c\in\range(V_r)$, the numerator can be replaced
by $\bar a_{x^\star}$.
\end{corollary}

\begin{proof}
For one fixed $x$, use the Gaussian representation
of its normalized error from
Proposition~\ref{prop:stable}.
The rowwise Gaussian bound, with failure probability
$\delta/4$, gives
$\|\widetilde Eg\|_\infty
\le\|\widetilde E\|_{2\to\infty}
\sqrt{2\log(8m/\delta)}$.
The Gaussian norm bound, with
$t=\sqrt{2\log(4/\delta)}$, gives
\[
\|\widetilde Eg\|_2
\le\|\widetilde E\|_\op
\left(\sqrt{\sr(\widetilde E)}
+\sqrt{2\log(4/\delta)}\right)
\]
with failure probability at most $\delta/4$.

Intersect these two events with the single event
$Z\ge q/2$.
Both error estimates then hold for the same point,
so $\|e_x(S)\|_\infty\le\bar a_x$
with probability at least $1-\delta/2-e^{-q/16}$.
A union bound over $x^0$ and $x^\star$ gives simultaneous
error bounds with probability at least
$1-\delta-2e^{-q/16}$.
Apply Theorem~\ref{thm:interpolation} with
$\beta_0=\bar a_{x^0}$ and
$\beta_\star=\bar a_{x^\star}$.
No independence between the errors at the two points
is required.
\end{proof}

\subsection{A coarse bound for a general rank reference}
\label{app:coarse}

When $EV_r=0$ is not assumed, reconstruction errors
can instead be bounded using operator norms.
Let $A=A_r+E$ be as in \eqref{eq:rank-reference},
set $\varepsilon=\|E\|_\op$, and suppose $SV_r$
has full column rank.
Define
\[
K=\frac{\|S\|_\op}{\sigma_{\min}(SV_r)},
\qquad
D_K(x)=\|x\|_2+K\|V_r^\top x\|_2.
\]
The construction \eqref{eq:reconstruction} and the
identity \eqref{eq:matching} give, for every $x$,
\[
\|T_Sx\|_2\le K\|V_r^\top x\|_2,
\qquad
\|A(T_Sx-x)\|_\infty\le\varepsilon D_K(x).
\]

Write $\tau=\min_i s_i^0>0$,
$\Lambda=\|\lambda^\star\|_1$,
$\eta_0=\varepsilon D_K(x^0)$, and
$\eta_\star=\varepsilon D_K(x^\star)$.
If $\eta_0<\tau$, the reconstructed Slater point
has slack at least $\tau-\eta_0$ in every constraint,
while the violations at the reconstructed optimizer
are at most $\eta_\star$.
Interpolation with weight
$\omega=\eta_\star/(\tau-\eta_0+\eta_\star)$
therefore restores feasibility.

The objective losses at the two reconstructed points
are at most $\Lambda\eta_\star$ and
$G_0+\Lambda\eta_0$, respectively.
Taking the same convex combination gives
\begin{equation}\label{eq:coarse-upper}
\Delta(S)
\le
\frac{\eta_\star(G_0+\tau\Lambda)}{\tau-\eta_0+\eta_\star}.
\end{equation}
If $\eta_0\le\tau/2$, this simplifies to
$\Delta(S)\le
2\varepsilon D_K(x^\star)(\Lambda+G_0/\tau)$.

For $k>r$ and $t\ge0$ such that $\alpha_{r,k}(t)>0$,
Proposition~\ref{prop:gaussian-operator} gives
\[
K\le\frac{L_{n,k}(t)}{\alpha_{r,k}(t)}
\]
with probability at least $1-2e^{-t^2/2}$.
Unlike the fixed-vector estimates, this operator bound
controls reconstruction errors simultaneously for all
$x$, at the cost of coarser constants.

\section{Gap programs and alternative lower bounds}
\label{app:dual}

We first express the objective loss through shifted dual multipliers.
We then introduce an auxiliary LP that assigns equal weight
to the slacks on $J$ and use it to construct feasible dual certificates.

\subsection{An unweighted slack program and its dual}

\paragraph{Dual certificates for objective loss.}
The loss also has a direct interpretation through LP duality.
Projection replaces the dual equalities $A^\top\lambda=c$
by $SA^\top\lambda=Sc$, which may allow a smaller dual
objective value. By strong duality, the decrease from the original optimum
is exactly the objective loss of the projected LP.

\begin{proposition}[Dual representation of the objective loss]
\label{prop:loss-dual}
If $P_S$ is feasible, then
\begin{equation}\label{eq:loss-dual}
\Delta(S)
=\max\{-b^\top h:SA^\top h=0,\ h\ge-\lambda^\star\},
\end{equation}
and the maximum is attained.
\end{proposition}

\begin{proof}
The dual of $P_S$ is
$\min\{b^\top\lambda:SA^\top\lambda=Sc,\ \lambda\ge0\}$.
Since $P_S$ is feasible with finite optimal value,
strong duality gives an attained dual minimum equal
to $v_S^\star$.
Let ${h=\lambda-\lambda^\star}$, so that ${\lambda=\lambda^\star+h}$. Using
$A^\top\lambda^\star=c$, the constraints become
$SA^\top h=0$ and $h\ge-\lambda^\star$.
Moreover, $b^\top\lambda^\star=v^\star$, so subtracting
the dual minimum from $v^\star$ gives
\eqref{eq:loss-dual}.
\end{proof}

Thus, any $h$ satisfying the constraints in
\eqref{eq:loss-dual} certifies
$\Delta(S)\ge-b^\top h$, since the maximum in \eqref{eq:loss-dual} is at least its value at any feasible $h$.
In particular, if ${b^\top h<0}$ holds for such an $h$, then ${\Delta(S)>0}$,
without requiring an optimizer of the projected LP.
The same inequality remains valid when $P_S$ is
infeasible, by the convention $\Delta(S)=+\infty$.

Let $J=\supp(\lambda^\star)$, $I_0=J^c$, and let
$p=\one_J\in\R^m$ be the indicator of $J$.
Define
\begin{equation}\label{eq:gp}
\gp(P,S)
=\min\{p^\top(b-Ax):Ax\le b,\ x\in\LS\},
\end{equation}
with value $+\infty$ if $P_S$ is infeasible.
For a feasible projected LP, the objective is nonnegative,
so this minimum is finite and attained.
The program measures the smallest total slack on the
constraints with positive optimal dual multipliers.

\begin{proposition}[Gap comparison and dual representation]
\label{prop:gap-dual}
If $P_S$ is feasible, then
\begin{equation}\label{eq:gap-sandwich}
\mu\,\gp(P,S)
\le\Delta(S)
\le\|\lambda^\star\|_\infty\gp(P,S).
\end{equation}
Moreover, with
$\mathcal D_S=\{d:SA^\top d=0,\ d\ge-p\}$,
\begin{equation}\label{eq:dual-gaps}
\gp(P,S)=\max_{d\in\mathcal D_S}(-b^\top d),
\end{equation}
and the maximum is attained.
The comparison \eqref{eq:gap-sandwich} also holds
in the extended sense when $P_S$ is infeasible.
\end{proposition}

\begin{proof}
For every feasible $x$, the weighted-slack identity gives
\[
\mu p^\top(b-Ax)
\le c^\top(x^\star-x)
\le\|\lambda^\star\|_\infty p^\top(b-Ax).
\]
Minimizing over the feasible points of $P_S$ proves
\eqref{eq:gap-sandwich}.

In reduced variables, the gap program is
$\min_{AS^\top z\le b}p^\top(b-AS^\top z)$.
Its dual is
\[
\max\{b^\top(p-q):
      SA^\top q=SA^\top p,\ q\ge0\}.
\]
Setting $d=q-p$ gives \eqref{eq:dual-gaps}.
Equality of the attained optimal values follows from
LP duality.
If $P_S$ is infeasible, both $\gp(P,S)$ and $\Delta(S)$
are $+\infty$, so \eqref{eq:gap-sandwich} remains valid.
\end{proof}

The vector $d$ is a shifted dual variable, with
$d_i\ge-1$ on $J$ and $d_i\ge0$ on $I_0$.
Every feasible choice of $d$ gives the certificate
$\Delta(S)\ge-\mu b^\top d$.

To construct such vectors, write a compact SVD
$A=U\Sigma V^\top$ and set $M=U\Sigma^{-1}$.
Every $d\in\R^m$ has a unique decomposition
$d=Mw+z$, where $z\in\ker(A^\top)$.
Then $A^\top d=Vw$, so $SA^\top d=0$ is equivalent
to $w\in\ker(SV)$.
The component $z$ can change the entries of $d$
without changing this equality.

For comparison, the direct argument in
Theorem~\ref{thm:lower} also gives
$\gp(P,S)\ge
C_r^{-1}\|P_{\ker(SV_r)}V_r^\top x^\star\|_2$
under \eqref{eq:active-span}.
Any feasible point $\bar x$ of the projected LP gives
the upper bounds
$\gp(P,S)\le p^\top(b-A\bar x)$ and
$\Delta(S)\le(\lambda^\star)^\top(b-A\bar x)$.

\subsection{Correcting the shifted dual vector in the nullspace}
\label{app:nullspace}

For a general rank-$r$ reference in
\eqref{eq:rank-reference}, define
\begin{equation}\label{eq:MBF}
M_r=U_r\Sigma_r^{-1},\qquad
F_r=E^\top M_r,\qquad
B_r=V_r+F_r=A^\top M_r.
\end{equation}
We start with a vector $M_rw$ and seek a correction
in $\ker(A^\top)$ that makes its entries on $I_0$ zero.
This enforces the sign constraints outside $J$
without changing $A^\top M_rw$.

\begin{proposition}[Prescribing nullspace coordinates]
\label{prop:nullspace}
The map $\ker(A^\top)\to\R^{I_0}$,
$z\mapsto z_{I_0}$, is onto if and only if
$\rank(A_J)=\rank(A)$.
Under this condition, a right inverse is
\begin{equation}\label{eq:Q}
(Qu)_{I_0}=u,\qquad
(Qu)_J=-(A_J^\top)^\dagger A_{I_0}^\top u.
\end{equation}
The corrected vector
$d(w)=M_rw-Q\bigl((M_rw)_{I_0}\bigr)$ satisfies
\begin{equation}\label{eq:corrected-identities}
d(w)_{I_0}=0,\qquad
A^\top d(w)=B_rw,\qquad
b^\top d(w)=\langle B_r^\top x^\star,w\rangle.
\end{equation}
Choose $R_{1,r}>0$ such that
\begin{equation}\label{eq:radius}
R_{1,r}\left(
\|(M_r)_J\|_{2\to\infty}
+\|Q_J\|_{2\to\infty}\|(M_r)_{I_0}\|_\op
\right)\le1.
\end{equation}
Then $\|w\|_2\le R_{1,r}$ implies $d(w)\ge-p$.
When the coefficient in parentheses is positive,
its reciprocal is an admissible choice of $R_{1,r}$.
\end{proposition}

\begin{proof}
Prescribing $z_{I_0}=u$ in $A^\top z=0$ requires solving
$A_J^\top z_J=-A_{I_0}^\top u$.
This is possible for every $u$ precisely when
$\range(A_{I_0}^\top)\subseteq\range(A_J^\top)$,
equivalently $\rank(A_J)=\rank(A)$.
Under this condition, \eqref{eq:Q} solves the equation,
so $A^\top Q=0$.

The definition of $d(w)$ now gives
$d(w)_{I_0}=0$ and $A^\top d(w)=B_rw$.
Since $b_J=A_Jx^\star$,
\[
b^\top d(w)
=b_J^\top d(w)_J
=(x^\star)^\top A_J^\top d(w)_J
=\langle B_r^\top x^\star,w\rangle.
\]
Finally,
\[
\|d(w)_J\|_\infty
\le
\left(
\|(M_r)_J\|_{2\to\infty}
+\|Q_J\|_{2\to\infty}\|(M_r)_{I_0}\|_\op
\right)\|w\|_2.
\]
For $\|w\|_2\le R_{1,r}$, this is at most one.
Together with $d(w)_{I_0}=0$, it gives $d(w)\ge-p$.
\end{proof}

If $|J|=\rho=\rank(A)$ and the rows of $A_J$
are independent, the coordinate map in
Proposition~\ref{prop:nullspace} is bijective:
its domain and codomain both have dimension $m-\rho$.

Under the rank condition of the proposition, any
$w\in\ker(SB_r)$ with $\|w\|_2\le R_{1,r}$ produces
a feasible vector $d(w)$ for the dual gap program.
Maximizing its objective over this ball gives
\begin{equation}\label{eq:corrected-lower}
\gp(P,S)
\ge R_{1,r}\|P_{\ker(SB_r)}B_r^\top x^\star\|_2.
\end{equation}
Indeed, its objective is
$-b^\top d(w)=-\langle B_r^\top x^\star,w\rangle$.
If $P_S$ is infeasible, the bound holds by the
definition of $\gp(P,S)$.

\subsection{A polar bound for a general reference}
\label{app:polar}

For a general reference, $B_r$ need not have orthonormal
columns. Its polar decomposition separates the subspace
$\range(B_r)$ from the scaling within that subspace.

\begin{theorem}[General-reference lower bound]
\label{thm:polar}
Assume $\rank(A_J)=\rank(A)$ and that $B_r$ in
\eqref{eq:MBF} has full column rank.
Write $B_r=\widehat V_rH_r$, where $\widehat V_r$
has orthonormal columns and $H_r\succ0$.
For every realization of $S$,
\begin{equation}\label{eq:polar-det}
\gp(P,S)
\ge R_{1,r}\sigma_{\min}(B_r)
\|P_{\ker(S\widehat V_r)}
  \widehat V_r^\top x^\star\|_2.
\end{equation}
If $k<r$, then, with probability at least
$1-2e^{-(r-k)/16}$,
\begin{equation}\label{eq:polar-prob}
\Delta(S)
\ge\frac{\mu R_{1,r}}{2\kappa(B_r)}
\sqrt{\frac{r-k}{r}}\,
\|B_r^\top x^\star\|_2,
\end{equation}
where
$\kappa(B_r)=\sigma_{\max}(B_r)/\sigma_{\min}(B_r)$.
If $\eta_r=\|F_r\|_\op<1$, the factor
$\kappa(B_r)^{-1}$ can be replaced by
$(1-\eta_r)/(1+\eta_r)$.
\end{theorem}

\begin{proof}
Suppose first that $P_S$ is feasible.
For $z\in\ker(S\widehat V_r)$, set $w=H_r^{-1}z$.
Then $SB_rw=0$ and
$\|w\|_2\le\|z\|_2/\sigma_{\min}(B_r)$.
Thus, if $\|z\|_2\le R_{1,r}\sigma_{\min}(B_r)$,
Proposition~\ref{prop:nullspace} gives a feasible
dual vector $d(w)$ with objective
\[
-b^\top d(w)
=-\langle B_r^\top x^\star,w\rangle
=-\langle\widehat V_r^\top x^\star,z\rangle.
\]
Maximizing over this ball proves \eqref{eq:polar-det}.
The infeasible case follows from $\gp(P,S)=+\infty$.

For $k<r$, apply Lemma~\ref{lem:haar} to the Haar subspace
$\ker(S\widehat V_r)$.
Using \eqref{eq:gap-sandwich} and
$\|B_r^\top x^\star\|_2
\le\sigma_{\max}(B_r)\|\widehat V_r^\top x^\star\|_2$
gives \eqref{eq:polar-prob}.

Finally, $B_r=V_r+F_r$ implies
$(1-\eta_r)\|y\|_2\le\|B_ry\|_2
\le(1+\eta_r)\|y\|_2$.
For $\eta_r<1$, these bounds give
$\kappa(B_r)^{-1}\ge(1-\eta_r)/(1+\eta_r)$.
\end{proof}

\subsection{Vectors without a nullspace correction}
\label{app:uncorrected}

A simpler construction omits the correction and requires
the initial vector to vanish on $I_0$.
Suppose $\rank(A)=n$, write $A=U\Sigma V^\top$,
and put $M=U\Sigma^{-1}$.
Define
\[
H=\ker(M_{I_0}),\qquad
d_H=\dim H,\qquad
L=H\cap\ker(SV).
\]
Choose finite $R_0>0$ such that
$R_0\|M_J\|_{2\to\infty}\le1$.
For $w\in L$ with $\|w\|_2\le R_0$, the vector $d=Mw$
satisfies $d_{I_0}=0$, $d_J\ge-\one$, and $SA^\top d=0$.
Maximizing $-b^\top Mw$ over this ball gives
$\gp(P,S)\ge R_0\|P_LM^\top b\|_2$.

For $k<d_H$, the restriction of $SV$ to an orthonormal
basis of $H$ is Gaussian.
Hence $L$ is a Haar-distributed subspace of dimension
$d_H-k$ within $H$.
Lemma~\ref{lem:haar} and \eqref{eq:gap-sandwich} give
\begin{equation}\label{eq:uncorrected}
\Delta(S)
\ge\frac{\mu R_0}{2}
\sqrt{\frac{d_H-k}{d_H}}\,
\|P_HM^\top b\|_2
\end{equation}
with probability at least $1-2e^{-(d_H-k)/16}$.

If $|J|=n$ and $A_J$ is nonsingular, then $|I_0|=m-n$.
Under the additional condition $\rank(M_{I_0})=m-n$,
we obtain $d_H=2n-m$.
The bound then applies for $k<2n-m$, requiring $m<2n$.
These restrictions arise from imposing $w\in H$.
The nullspace correction in
Section~\ref{app:nullspace} avoids this additional
restriction on $w$.

\subsection{An additive perturbation bound}
\label{app:perturbation}

The polar bound uses the actual subspace $\range(B_r)$.
An alternative is to compare $\ker(SB_r)$ with
$\ker(SV_r)$ and control the difference between their
orthogonal projectors.

\begin{proposition}[Nullspace perturbation]
\label{prop:perturbation}
Let $G_{\rm ref}\in\R^{k\times r}$ have full row rank,
with $k<r$.
Put $G=G_{\rm ref}+D$,
$\sigma=\sigma_{\min}^{+}(G_{\rm ref})$, and
$\zeta=\|D\|_\op$.
If $\zeta<\sigma$, both nullspaces have dimension $r-k$
and
\begin{equation}\label{eq:projector-perturbation}
\|P_{\ker G}-P_{\ker G_{\rm ref}}\|_\op
\le\frac{\zeta}{\sigma-\zeta}.
\end{equation}
If $\zeta\le\sigma/2$, the right-hand side is at most
$2\zeta/\sigma$.
\end{proposition}

\begin{proof}
Weyl's inequality gives
$\sigma_{\min}^{+}(G)\ge\sigma-\zeta>0$.
For a unit vector $x\in\ker G_{\rm ref}$, we have
$Gx=Dx$, so
\[
\|P_{(\ker G)^\perp}x\|_2
=\|G^\dagger Gx\|_2
\le\frac{\zeta}{\sigma-\zeta}.
\]
For subspaces of equal dimension, the largest one-sided
gap equals the norm of the difference of their orthogonal
projectors.
This proves \eqref{eq:projector-perturbation};
see also \citet{wedin1972perturbation}.
\end{proof}

Let $B_r=V_r+F_r$, $\eta_r=\|F_r\|_\op$,
$L_0=\ker(SV_r)$, and $L_E=\ker(SB_r)$.
For $k<r$, Proposition~\ref{prop:gaussian-operator}
gives, with probability at least $1-2e^{-t^2/2}$,
\[
\sigma_{\min}^{+}(SV_r)\ge\gamma_{r,k}(t),
\qquad
\|SF_r\|_\op\le L_{n,k}(t)\eta_r.
\]
If $L_{n,k}(t)\eta_r<\gamma_{r,k}(t)$, then
Proposition~\ref{prop:perturbation} gives, on this event,
\begin{equation}\label{eq:gaussian-projector-perturbation}
\|P_{L_E}-P_{L_0}\|_\op
\le
\frac{L_{n,k}(t)\eta_r}{\gamma_{r,k}(t)-L_{n,k}(t)\eta_r}.
\end{equation}

\begin{theorem}[Additive near-rank lower bound]
\label{thm:additive}
Assume $k<r$, $t\ge0$, $\rank(A_J)=\rank(A)$,
$\gamma_{r,k}(t)>0$, and
$L_{n,k}(t)\eta_r\le\gamma_{r,k}(t)/2$.
With probability at least
$1-2e^{-(r-k)/16}-2e^{-t^2/2}$,
\begin{equation}\label{eq:additive-lower}
\gp(P,S)
\ge R_{1,r}
\left[
\frac{1}{2}\sqrt{\frac{r-k}{r}}
-\frac{2L_{n,k}(t)\eta_r}{\gamma_{r,k}(t)}
\right]\|B_r^\top x^\star\|_2.
\end{equation}
Multiplying the right-hand side by $\mu$ gives
a lower bound for $\Delta(S)$.
\end{theorem}

\begin{proof}
Set $a=B_r^\top x^\star$.
Lemma~\ref{lem:haar} gives
$\|P_{L_0}a\|_2
\ge\frac{1}{2}\sqrt{(r-k)/r}\,\|a\|_2$
except on an event of probability at most
$2e^{-(r-k)/16}$.
On the Gaussian event in
\eqref{eq:gaussian-projector-perturbation},
the assumptions give
$\|P_{L_E}-P_{L_0}\|_\op
\le2L_{n,k}(t)\eta_r/\gamma_{r,k}(t)$.
Therefore,
\[
\|P_{L_E}a\|_2
\ge\|P_{L_0}a\|_2
-\|P_{L_E}-P_{L_0}\|_\op\|a\|_2.
\]
Combining these estimates with
\eqref{eq:corrected-lower} proves
\eqref{eq:additive-lower}.
A union bound gives the stated probability.
\end{proof}

The additive bound is positive when the expression
in brackets is positive.
The polar bound in Theorem~\ref{thm:polar} instead
uses $\range(B_r)$ and its conditioning, without
requiring a small perturbation of $\ker(SV_r)$.

\section{Numerical protocol and finite checks}\label{app:computation}
\subsection{Triangle LP protocol}
The original optimum of \eqref{eq:triangles} is $r$. Projected LPs use a reduced QR basis of $S^\top$, which represents the same decision subspace; the analytical bounds use $S$ itself. All solver variables are unrestricted in sign. The reported implementation, \texttt{reproduce\_experiments.py}, uses seed \texttt{20260919}. Its environment is Python~3.12.14, NumPy~2.3.5, SciPy~1.17.0, Matplotlib~3.10.8, and bundled HiGHS~1.8.0. The primal and dual feasibility tolerances are $10^{-9}$.

The recorded results in \texttt{data/computational\_checks.json} report optimal solver status for all $1620$ triangle LPs and a maximum primal violation of $2.80011\times10^{-9}$. The script compares the deterministic lower and constructive upper bounds with allowance $2\times10^{-8}$. Raw outputs are recorded in \texttt{data/triangle\_raw.csv}; the summary and table source are \texttt{data/triangle\_summary.csv} and \texttt{data/triangle\_table.tex}. These are checks of sampled random matrices and floating-point solver outputs.

\subsection{Finite identity and inequality checks}
The same protocol tests $20$ bounded full-column-rank LPs with $n=12$, $m=36$, and a rank-$4$ reference, each at $k=3$ and $k=7$. The resulting $40$ configurations check the gap-program primal--dual identity, weighted duality, gap comparison, direct and polar lower bounds, nullspace-correction identities and radii, normalized interpolation, and row scaling. The support is selected numerically by $\lambda_i>10^{-8}$ and ranks are numerical, not exact support or rank certificates.

The recorded maximum relative identity discrepancy is $2.15001\times10^{-15}$. Inequality excesses are below the comparison allowance $10^{-7}$. The fields use the scalings of their individual tests; one-sided inequality excesses are clipped below at zero, so the reported fields are not a common relative-error metric.

\subsection{Distribution and second-moment diagnostics}
A $3000$-draw diagnostic with $r=6$, $k=10$, and $q=5$ compares the inverse-Gram scale with $\chi_5^2$. The recorded Kolmogorov--Smirnov statistic is $0.0126882$, with $p$-value $0.714600$. A conditional-normal diagnostic has statistic $0.0215206$ and $p$-value $0.122416$. These diagnostics concern finite samples; the distribution and independence statements are proved in Appendix~\ref{app:fixed-proof}.

The protocol \texttt{stable\_rank\_checks.py}, with seed \texttt{20260920}, uses $12000$ random matrices for one fixed matrix/reference and vector, with
\[
 (m,n,r,k,q)=(72,60,5,34,30).
\]
Its general rank reference satisfies $EV_r=0$ and has normalized residual stable rank $8.47$; it need not be the truncated SVD. The recorded file \texttt{data/stable\_rank\_checks.json} gives relative second-moment discrepancy $1.35737\times10^{-3}$ and row-scaling discrepancy $3.23901\times10^{-16}$. No bound exceedances are reported at $t=3$ with comparison allowance $10^{-11}$. This finite check does not establish the analytical failure probability and does not test $q\le2$. The moment identity \eqref{eq:stable-moment} assumes $q>2$.

\section*{Statements and declarations}
\paragraph{Data and code availability}
The scripts and recorded data for the numerical experiments in
Appendix~\ref{app:computation} are provided in the accompanying
reproducibility archive.
\paragraph{Use of AI-assisted tools}
ChatGPT was used to assist with manuscript restructuring,
language editing, and preliminary checks of proofs.

\phantomsection
\pdfbookmark[1]{References}{references}
\bibliographystyle{plainnat}
\bibliography{references_v5}

@article{akchen2025column,
  author={Akchen, Yi-Chun and Mi{\v{s}}i{\'{c}}, Velibor V.},
  title={Column-Randomized Linear Programs: Performance Guarantees and Applications},
  journal={Operations Research}, year={2025}, volume={73}, number={3},
  pages={1366--1383}, doi={10.1287/opre.2020.0494}
}

@article{amelunxen2014living,
  author={Amelunxen, Dennis and Lotz, Martin and McCoy, Michael B. and Tropp, Joel A.},
  title={Living on the edge: Phase transitions in convex programs with random data},
  journal={Information and Inference}, year={2014}, volume={3}, number={3},
  pages={224--294}, doi={10.1093/imaiai/iau005}, url={https://arxiv.org/abs/1303.6672}
}

@article{burke1993weak,
  author={Burke, James V. and Ferris, Michael C.},
  title={Weak sharp minima in mathematical programming},
  journal={SIAM Journal on Control and Optimization}, year={1993},
  volume={31}, number={5}, pages={1340--1359},
  url={https://sites.math.washington.edu/~burke/papers/reprints/19-WSM-burke-ferris.pdf},
  doi={10.1137/0331063}
}

@article{cartis2020rego,
  author={Cartis, Coralia and Otemissov, Adilet},
  title={A dimensionality reduction technique for unconstrained global optimization of functions with low effective dimensionality},
  journal={Information and Inference}, year={2022}, volume={11}, number={1},
  pages={167--201}, doi={10.1093/imaiai/iaab011},
  url={https://arxiv.org/abs/2003.09673}
}

@article{cartis2023bound,
  author={Cartis, Coralia and Massart, Estelle and Otemissov, Adilet},
  title={Bound-constrained global optimization of functions with low effective dimensionality using multiple random embeddings},
  journal={Mathematical Programming}, year={2023}, volume={198}, number={1},
  pages={997--1058}, doi={10.1007/s10107-022-01812-9}
}

@article{cartis2023global,
  author={Cartis, Coralia and Massart, Estelle and Otemissov, Adilet},
  title={Global optimization using random embeddings},
  journal={Mathematical Programming}, year={2023}, volume={200}, number={2},
  pages={781--829}, doi={10.1007/s10107-022-01871-y}
}

@article{dambrosio2020randomQP,
  author={D'Ambrosio, Claudia and Liberti, Leo and Poirion, Pierre-Louis and Vu, Ky},
  title={Random projections for quadratic programs},
  journal={Mathematical Programming}, year={2020}, volume={183}, number={1--2}, pages={619--647},
  doi={10.1007/s10107-020-01517-x}
}

@incollection{davidson2001local,
  author={Davidson, Kenneth R. and Szarek, Stanislaw J.},
  title={Local operator theory, random matrices and {Banach} spaces},
  booktitle={Handbook of the Geometry of Banach Spaces},
  editor={Johnson, William B. and Lindenstrauss, Joram},
  publisher={North-Holland}, year={2001}, volume={1}, pages={317--366},
  doi={10.1016/S1874-5849(01)80010-3}
}

@article{halko2011finding,
  author={Halko, Nathan and Martinsson, Per-Gunnar and Tropp, Joel A.},
  title={Finding structure with randomness: Probabilistic algorithms for constructing approximate matrix decompositions},
  journal={SIAM Review}, year={2011}, volume={53}, number={2}, pages={217--288},
  url={https://arxiv.org/abs/0909.4061},
  doi={10.1137/090771806}
}

@article{hoffman1952approximate,
  author={Hoffman, Alan J.},
  title={On approximate solutions of systems of linear inequalities},
  journal={Journal of Research of the National Bureau of Standards},
  year={1952}, volume={49}, number={4}, pages={263--265},
  doi={10.6028/jres.049.027}
}

@article{lacotte2022adaptive,
  author={Lacotte, Jonathan and Pilanci, Mert},
  title={Adaptive and oblivious randomized subspace methods for high-dimensional optimization: Sharp analysis and lower bounds},
  journal={IEEE Transactions on Information Theory}, year={2022},
  volume={68}, number={5}, pages={3281--3303},
  url={https://arxiv.org/abs/2012.07054},
  doi={10.1109/TIT.2022.3146206}
}

@article{laurent2000adaptive,
  author={Laurent, B{\'{e}}atrice and Massart, Pascal},
  title={Adaptive estimation of a quadratic functional by model selection},
  journal={The Annals of Statistics}, year={2000}, volume={28}, number={5},
  pages={1302--1338}, doi={10.1214/aos/1015957395}
}

@article{liberti2021randomConic,
  author={Liberti, Leo and Poirion, Pierre-Louis and Vu, Ky},
  title={Random projections for conic programs},
  journal={Linear Algebra and its Applications}, year={2021}, volume={626},
  pages={204--220},
  doi={10.1016/j.laa.2021.06.010}
}

@inproceedings{liberti2022practicalLP,
  author={Liberti, Leo and Manca, Benedetto and Poirion, Pierre-Louis},
  title={Practical performance of random projections in linear programming},
  booktitle={20th International Symposium on Experimental Algorithms (SEA 2022)},
  series={Leibniz International Proceedings in Informatics},
  year={2022}, volume={233}, pages={21:1--21:15},
  publisher={Schloss Dagstuhl--Leibniz-Zentrum f{\"u}r Informatik},
  doi={10.4230/LIPIcs.SEA.2022.21}
}

@article{martinsson2020randomized,
  author={Martinsson, Per-Gunnar and Tropp, Joel A.},
  title={Randomized numerical linear algebra: Foundations and algorithms},
  journal={Acta Numerica}, year={2020}, volume={29}, pages={403--572},
  url={https://arxiv.org/abs/2002.01387},
  doi={10.1017/S0962492920000021}
}

@article{nedic2009approximate,
  author={Nedi{\'{c}}, Angelia and Ozdaglar, Asuman},
  title={Approximate primal solutions and rate analysis for dual subgradient methods},
  journal={SIAM Journal on Optimization}, year={2009}, volume={19}, number={4},
  pages={1757--1780}, doi={10.1137/070708111}
}

@article{pilanci2015randomized,
  author={Pilanci, Mert and Wainwright, Martin J.},
  title={Randomized sketches of convex programs with sharp guarantees},
  journal={IEEE Transactions on Information Theory}, year={2015},
  volume={61}, number={9}, pages={5096--5115},
  url={https://arxiv.org/abs/1404.7203},
  doi={10.1109/TIT.2015.2450722}
}

@article{pilanci2016iterative,
  author={Pilanci, Mert and Wainwright, Martin J.},
  title={Iterative {Hessian} sketch: Fast and accurate solution approximation for constrained least-squares},
  journal={Journal of Machine Learning Research}, year={2016},
  volume={17}, number={53}, pages={1--38},
  url={https://jmlr.org/papers/v17/14-460.html}
}

@article{vu2018randomLP,
  author={Vu, Ky and Poirion, Pierre-Louis and Liberti, Leo},
  title={Random projections for linear programming},
  journal={Mathematics of Operations Research}, year={2018},
  volume={43}, number={4}, pages={1051--1071}, doi={10.1287/moor.2017.0894}
}

@article{vu2019membership,
  author={Vu, Ky and Poirion, Pierre-Louis and Liberti, Leo},
  title={Gaussian random projections for {Euclidean} membership problems},
  journal={Discrete Applied Mathematics}, year={2019}, volume={253}, pages={93--102},
  doi={10.1016/j.dam.2018.08.025}
}

@article{wang2016rembo,
  author={Wang, Ziyu and Hutter, Frank and Zoghi, Masrour and Matheson, David and de Freitas, Nando},
  title={{Bayesian} optimization in a billion dimensions via random embeddings},
  journal={Journal of Artificial Intelligence Research}, year={2016}, volume={55},
  pages={361--387}, url={https://arxiv.org/abs/1301.1942},
  doi={10.1613/jair.4806}
}

@article{wedin1972perturbation,
  author={Wedin, Per-{\AA}ke},
  title={Perturbation bounds in connection with singular value decomposition},
  journal={BIT Numerical Mathematics}, year={1972}, volume={12}, number={1},
  pages={99--111}, doi={10.1007/BF01932678}
}

@article{woodruff2014sketching,
  author={Woodruff, David P.}, title={Sketching as a tool for numerical linear algebra},
  journal={Foundations and Trends in Theoretical Computer Science},
  year={2014}, volume={10}, number={1--2}, pages={1--157}, doi={10.1561/0400000060}
}

@inproceedings{zhang2013dual,
  author={Zhang, Lijun and Mahdavi, Mehrdad and Jin, Rong and Yang, Tianbao and Zhu, Shenghuo},
  title={Recovering the optimal solution by dual random projection},
  booktitle={Proceedings of the 26th Annual Conference on Learning Theory},
  series={Proceedings of Machine Learning Research}, year={2013}, volume={30},
  pages={135--157}, publisher={PMLR}, url={https://proceedings.mlr.press/v30/Zhang13a.html}
}

@article{poirion2-laa,
  key={poirion2-laa},
  author={Poirion, Pierre-Louis and Louren{\c{c}}o, Bruno F. and Takeda, Akiko},
  title={Random projections of linear and semidefinite problems with linear inequalities},
  journal={Linear Algebra and its Applications},
  volume={664}, pages={24--60}, year={2023},
  doi={10.1016/j.laa.2023.01.013}
}

@techreport{deyxu26,
  author={Dey, Santanu S. and Xu, Jingye},
  title={Random projection with linear equalities and inequalities},
  institution={arXiv}, number={2610.09324}, year={2026},
  eprint={2610.09324}, archivePrefix={arXiv}, primaryClass={math.OC},
  url={https://arxiv.org/abs/2610.09324}
}

@article{Eckart1936,
  author={Eckart, Carl and Young, Gale},
  title={The approximation of one matrix by another of lower rank},
  journal={Psychometrika}, year={1936}, volume={1}, number={3},
  pages={211--218}, doi={10.1007/BF02288367}
}

@article{Mirsky1960,
  author={Mirsky, L.},
  title={Symmetric gauge functions and unitarily invariant norms},
  journal={The Quarterly Journal of Mathematics}, year={1960},
  volume={11}, number={1}, pages={50--59}, doi={10.1093/qmath/11.1.50}
}

@article{Udell2019,
  author={Udell, Madeleine and Townsend, Alex},
  title={Why are big data matrices approximately low rank?},
  journal={SIAM Journal on Mathematics of Data Science}, year={2019},
  volume={1}, number={1}, pages={144--160}, doi={10.1137/18M1183480}
}
\end{document}